\documentclass[10pt,a4paper]{article}

\usepackage[T1]{fontenc}
\usepackage[utf8]{inputenc}
\usepackage{lmodern}
\usepackage{amsmath,amssymb,amsthm,mathtools}
\usepackage{geometry}
\usepackage{microtype}
\usepackage{enumitem,dsfont}
\usepackage{hyperref,stackrel,stmaryrd}

\hypersetup{colorlinks=true,linkcolor=blue,citecolor=blue,urlcolor=blue}
\theoremstyle{plain}
\newtheorem{theorem}{Theorem}[section]
\newtheorem{lemma}[theorem]{Lemma}
\newtheorem{proposition}[theorem]{Proposition}
\newtheorem{corollary}[theorem]{Corollary}
\newtheorem{definition}[theorem]{Definition}
\newtheorem{remark}[theorem]{Remark}
\newtheorem{example}[theorem]{Example}

\newcommand{\T}{\mathcal{T}}

\newcommand{\Pcal}{\mathcal{P}}
\newcommand{\Ocal}{\mathcal{O}}
\newcommand{\Fcal}{\mathcal{F}}

\newcommand{\Scal}{\mathcal{S}}
\newcommand{\Hcal}{\mathcal{H}}
\newcommand{\Mcal}{\mathcal{M}}
\newcommand{\Ecal}{\mathcal{E}}
\newcommand{\esssup}{\operatorname*{ess\,sup}}
\newcommand{\1}{\mathbf{1}}
\newcommand{\dd}{\,\mathrm{d}}

\title{\bfseries Reflected Backward Stochastic Differential Equations\\
	on Meyer $\sigma$-Fields and Nonlinear Optimal Stopping}
\author{Badr Elmansouri\footnote{Cadi Ayyad University, National School of Applied Sciences of Marrakech (ENSA-M), Laboratory for Complex Systems Modeling (LMSC), Avenue Abdelkrim Khattabi, BP 575, Gu\'eliz, Marrakech 40000, Morocco. Email: \url{b.elmansouri@uca.ac.ma}} \qquad Anas Ouknine\footnote{Laboratoire de Mathématiques Raphaël Salem (LMRS), CNRS UMR 6085, Université de Rouen Normandie, France. Emails: \url{anas.ouknine1@univ-rouen.fr} and \url{anasouknine@gmail.com}} \qquad Youssef Ouknine\footnote{Cadi Ayyad University, Faculty of Sciences Semlalia (FSSM), Department of Mathematics,  B.P. 2390, Marrakesh 40000, Morocco; and Mohammed VI Polytechnic University, Africa Business School, Rabat, Morocco. Emails: \url{ouknine@uca.ac.ma} and \url{youssef.ouknine@um6p.ma}}}
\date{\today}

\begin{document}
	\maketitle
	
	\begin{abstract}
		Meyer $\sigma$-fields $\Lambda$, lying between the predictable and the optional $\sigma$-fields of a filtration, describe information structures in which some surprises can be acted upon at the moment they occur and others only immediately afterwards. We develop the theory of reflected backward stochastic differential equations on such a $\sigma$-field, in a general filtration supporting a Brownian motion and possibly discontinuous martingales, with an arbitrary, possibly completely irregular, $\Lambda$-measurable obstacle and a Lipschitz driver.
		The building blocks are as follows. We introduce a $\Lambda$-nonlinear expectation, generated by a backward equation of a new type in which the orthogonal martingale is replaced by its $\Lambda$-projection, and prove that it is time consistent along $\Lambda$-stopping times. We derive an Itô--Mertens formula for the resulting làdlàg processes. We then prove existence and uniqueness of the $\Lambda$-reflected BSDE, together with a priori estimates. Its solution is the value of a nonlinear optimal stopping problem over $\Lambda$-stopping times, and this value is attained by El Karoui's divided stopping times \cite{ElKaroui1981}, for every Lipschitz driver. The predictable and the optional theories are recovered as the two extreme cases.
	\end{abstract}
	
	
	
	\section{Introduction}\label{sec:intro}
	
	Backward stochastic differential equations (BSDEs) were introduced in their nonlinear form by Pardoux and Peng \cite{PardouxPeng1990}. Reflected BSDEs, whose solution is constrained to stay above an obstacle by the action of a nondecreasing process subject to a Skorokhod minimality condition, were introduced by El Karoui et al.\ \cite{ElKaroui1997}. They give a probabilistic representation of obstacle problems and of optimal stopping problems in which the payoff is evaluated by a nonlinear expectation. When the obstacle is not right-continuous, the value process is no longer càdlàg. The relevant structure is then the Mertens decomposition of strong supermartingales, and the relevant calculus is the Gal'chouk--Lenglart change of variables formula \cite{Galchouk1981,Lenglart1980}. On this basis, Grigorova et al.\ \cite{Grigorova2017,Grigorova2020} developed the theory of RBSDEs with optional, completely irregular obstacles and the associated nonlinear optimal stopping problem, in a Brownian--Poisson setting. Baadi and Ouknine \cite{Baadi2017} extended it to a general filtration. A parallel \emph{predictable} theory, in which the obstacle and the stopping rules are predictable, was developed by Bouhadou and Ouknine \cite{Bouhadou2021}.
	
	The predictable and the optional $\sigma$-fields are the two extreme members of a family of $\sigma$-fields introduced by Lenglart \cite{Lenglart1980}, the \emph{Meyer $\sigma$-fields}. A Meyer $\sigma$-field $\Lambda$ with $\Pcal(\mathbb F)\subseteq\Lambda\subseteq\Ocal(\mathbb F)$ describes an agent who can react at the very moment of certain events, namely those whose occurrence times are $\Lambda$-stopping times, but only immediately after all other surprises. A typical example is the $\sigma$-field generated by the predictable processes and the indicator of a default time (Example~\ref{ex:Meyer-fields}). El Karoui \cite{ElKaroui1981} developed optimal stopping on a Meyer $\sigma$-field. She showed that the Snell envelope of a $\Lambda$-measurable reward is a $\Lambda$-supermartingale with a Mertens-type decomposition, and that optimal stopping rules exist in general only in the relaxed sense of \emph{divided stopping times}. Bank and Besslich \cite{BankBesslich2019} revisited and completed this theory.
	
	This paper develops the reflected-BSDE counterpart of El Karoui's theory, that is, nonlinear optimal stopping on a Meyer $\sigma$-field. The difficulty is structural rather than notational. In a general filtration, the solution of a BSDE contains a martingale $N$ orthogonal to the Brownian motion. The $f$-expectation $\Ecal^f_{S,\tau}[X]$ is therefore measurable with respect to $\Fcal_S$ but not with respect to the Meyer information $\Fcal^\Lambda_S$. As a consequence, the natural nonlinear value family $S\mapsto\esssup_\tau\Ecal^f_{S,\tau}[\xi_\tau]$ is not a system indexed by $\Lambda$-stopping times, and El Karoui's aggregation theory does not apply to it. The same phenomenon is responsible for the failure of time consistency if one simply restricts $\Ecal^f$ to $\Lambda$-stopping times.

	Our results are the following.
	
	\smallskip
	\noindent\emph{1. A time-consistent $\Lambda$-nonlinear expectation} (Section~\ref{sec:Lambda-expectation}). We define $\Ecal^{f,\Lambda}_{S,\tau}[X]:=\mathbb E[\Ecal^f_{S,\tau}[X]\,|\,\Fcal^\Lambda_S]$ and show that it is generated by the \emph{$\Lambda$-BSDE}
	\[
	Y_t=X+\int_t^Tf(r,Y_r,Z_r)\dd r-\int_t^TZ_r\dd W_r-\bigl(N_T-{}^{\Lambda}\!N_t\bigr),
	\]
	in which the orthogonal martingale is replaced by its $\Lambda$-projection. The operator $\Ecal^{f,\Lambda}$ is monotone, local, $L^2$-stable and, most importantly, time consistent along $\Lambda$-stopping times (Theorem~\ref{thm:Lambda-expectation}). The key observation is that projecting an intermediate value onto $\Fcal^\Lambda_\theta$ amounts to adding a single jump, at $\theta$, of a martingale strongly orthogonal to $W$. This jump leaves the solution unchanged strictly before $\theta$, even for drivers that are nonlinear in $(y,z)$.
	
	\smallskip
	\noindent\emph{2. An Itô--Mertens calculus on Meyer $\sigma$-fields} (Section~\ref{sec:Ito-Mertens}). Solutions are làdlàg $\Lambda$-measurable processes. Their jumps come from three sources: the predictable reflection, the right-jump reflection, and the projected martingale ${}^{\Lambda}N$, which jumps on both sides of a time point. We introduce the \emph{optional lift} $\widetilde Y=Y+N-{}^{\Lambda}N$. It is a strong optional semimartingale with the same one-sided limits as $Y$, and $Y={}^{\Lambda}\widetilde Y$. This yields an Itô--Mertens formula and energy identities (Theorem~\ref{thm:Ito-Mertens}, Corollary~\ref{cor:energy}). The identities contain one genuinely new term, a coupling between the right jumps of the reflection and $N-{}^{\Lambda}N$. This term vanishes in $\Fcal^\Lambda_S$-conditional expectation by a duality property of $\Lambda$-projections, but it is not pathwise small.
	
	\smallskip
	\noindent\emph{3. The linear $\Lambda$-Snell envelope as a reflected process} (Section~\ref{sec:linear-Snell}). We complete El Karoui's decomposition in three respects:
	\begin{itemize}[leftmargin=*]
		\item an $L^2$ bound for the reflection processes, obtained by a Garsia--Neveu argument on the non-right-continuous filtration $\mathbb F^\Lambda$;
		\item a martingale representation of the $\Lambda$-martingale part;
		\item a Skorokhod condition for the continuous part of the reflection, expressed through the upper semicontinuous envelope of the obstacle.
	\end{itemize}
	
	\smallskip
	\noindent\emph{4. Well-posedness of the $\Lambda$-reflected BSDE} (Sections~\ref{sec:LambdaRBSDE}--\ref{sec:Lipschitz}). The equation reads
	\[
	Y_t=\xi_T+\int_t^Tf(r,Y_r,Z_r)\dd r-\int_t^TZ_r\dd W_r-\bigl(N_T-{}^{\Lambda}\!N_t\bigr)+(A_T-A_t)+(C_{T-}-C_{t-}),
	\]
	with $Y\ge\xi$, a predictable reflection $A$ and a $\Lambda$-measurable right-jump reflection $C$, both subject to Skorokhod conditions. We prove existence and uniqueness, stability estimates and maximal inequalities (Theorems~\ref{thm:frozen} and~\ref{thm:Lipschitz}, Proposition~\ref{prop:Lipschitz-estimates}). No recollement or aggregation hypothesis on the nonlinear value family is needed.
	
	\smallskip
	\noindent\emph{5. Nonlinear optimal stopping on $\Lambda$} (Sections~\ref{sec:Lipschitz}--\ref{sec:divided}). The solution satisfies
	\[
	Y_S=\esssup_{\tau\in\T^\Lambda_S}\Ecal^{f,\Lambda}_{S,\tau}[\xi_\tau],\qquad S\in\T^\Lambda,
	\]
	and is the smallest $\Ecal^{f,\Lambda}$-supermartingale dominating $\xi$ (Theorem~\ref{thm:nonlinear-stopping}). The proof rests on a \emph{gap formula} which expresses $Y_S-\Ecal^{f,\Lambda}_{S,\tau}[\xi_\tau]$ through the reflection increments with positive weights. It yields $\varepsilon$-optimal stopping rules inside $\T^\Lambda$. The value is attained by El Karoui's divided stopping time built from the reflection processes, for \emph{every} Lipschitz driver (Theorem~\ref{thm:divided}). Ordinary optimal stopping times exist under upper semicontinuity of the obstacle provided this divided time is a $\Lambda$-stopping time (Corollary~\ref{cor:ordinary-optimal}).
	
	\smallskip
	For $\Lambda=\Ocal(\mathbb F)$ and $\Lambda=\Pcal(\mathbb F)$, the results reduce to those of \cite{Grigorova2017,Grigorova2020,Baadi2017} and \cite{Bouhadou2021}, respectively; see Remark~\ref{rem:endpoint-comparison} and the remarks after Definition~\ref{def:LambdaRBSDE}. Two consequences, comparison for ordered data and monotonicity of the value with respect to the information, are discussed in Section~\ref{sec:conclusion}.
	
\medskip
	The paper is organized as follows.
	\begin{itemize}[leftmargin=*]
		\item Section~\ref{sec:prelim} recalls Meyer $\sigma$-fields, projections and El Karoui's decomposition. It proves the auxiliary lemmas used throughout and recalls BSDEs in a general filtration and the Gal'chouk--Lenglart formula.
		\item Section~\ref{sec:Lambda-expectation} introduces the $\Lambda$-nonlinear expectation and the $\Lambda$-BSDE.
		\item Section~\ref{sec:Ito-Mertens} develops the Itô--Mertens calculus and the a priori estimates.
		\item Section~\ref{sec:linear-Snell} studies the linear $\Lambda$-Snell envelope.
		\item Section~\ref{sec:LambdaRBSDE} solves the $\Lambda$-reflected BSDE with a given driver process.
		\item Section~\ref{sec:Lipschitz} treats Lipschitz drivers and nonlinear optimal stopping.
		\item Section~\ref{sec:divided} is devoted to divided stopping times.
	\end{itemize}

	\section{Preliminaries}\label{sec:prelim}
	
	This section fixes the setting and collects the tools from the general theory of processes on which the paper rests. Subsections~\ref{subsec:Meyer}--\ref{subsec:proj} recall Lenglart's theory of Meyer $\sigma$-fields \cite{Lenglart1980} and El Karoui's theory of $\Lambda$-supermartingales \cite{ElKaroui1981}, in the form given by Bank and Besslich \cite{BankBesslich2019}. Subsections~\ref{subsec:maximal}--\ref{subsec:GL} contain the auxiliary results used in the sequel: maximal inequalities and a duality lemma for $\Lambda$-projections, upper envelopes of obstacles, BSDEs in a general filtration, and the Gal'chouk--Lenglart change of variables formula. Lemmas~\ref{lem:FLambdaS}, \ref{lem:proj-mart}, \ref{lem:esssup-sup}, \ref{lem:Doob-Lambda} and \ref{lem:dual-Lambda} are elementary but, to our knowledge, not stated in this form in the literature; we include short proofs.
	
	\subsection{Stochastic basis and notation}\label{subsec:basis}
	
	Throughout, $T\in(0,\infty)$ is a fixed horizon and $(\Omega,\Fcal,\mathbb F=(\Fcal_t)_{t\in[0,T]},\mathbb P)$ is a filtered probability space satisfying the usual conditions of right-continuity and completeness. We use the convention $\Fcal_{0-}:=\Fcal_0$. The process $W$ is a $d$-dimensional $\mathbb F$-Brownian motion. We do \emph{not} assume that $\mathbb F$ is generated by $W$, nor that $W$ has the predictable representation property. In particular, $\mathbb F$ may carry discontinuous martingales, and this is the situation in which the present theory is of interest (Remark~\ref{rem:why-projection}(c)).
	
	$\Pcal(\mathbb F)$ and $\Ocal(\mathbb F)$ denote the predictable and optional $\sigma$-fields on $\Omega\times[0,T]$. For the general theory of processes we refer to \cite{DellacherieMeyer1975,DellacherieMeyer1980,Jacod1979,HeWangYan2019}. For a làdlàg process $X$ we write $X_-$ and $X_+$ for its left- and right-limit processes, $\Delta X:=X-X_-$ and $\Delta_+X:=X_+-X$. Stochastic intervals are denoted by $\llbracket\cdot,\cdot\rrbracket$, and for a random time $S$ and $H\in\Fcal$ we put $S_H:=S\1_H+\infty\1_{H^c}$. We shall use the following spaces.
	\begin{itemize}[leftmargin=*]
		\item $\Scal^2$ is the space of càdlàg adapted processes $y$ with $\mathbb E[\sup_{t\le T}|y_t|^2]<\infty$.
		\item $\Hcal^2$ is the space of predictable $\mathbb R^d$-valued processes $z$ with $\|z\|^2_{\Hcal^2}:=\mathbb E\int_0^T|z_t|^2\dd t<\infty$.
		\item $\Mcal^2_\perp$ is the space of square-integrable càdlàg $\mathbb F$-martingales $n$ with $n_0=0$ and $\langle n,W^i\rangle=0$ for $i=1,\dots,d$.
	\end{itemize}
	For $n\in\Mcal^2_\perp$ we have $[n,W^i]=0$. Indeed, $[n,W^i]=\langle n^c,W^i\rangle$ is continuous and of finite variation, and it is a martingale because $\langle n,W^i\rangle=0$; hence it vanishes. Every square-integrable martingale $m$ admits the Kunita--Watanabe decomposition $m=m_0+\int_0^\cdot z\dd W+n$ with $z\in\Hcal^2$ and $n\in\Mcal^2_\perp$ \cite{Ansel}.
	
	\subsection{Meyer $\sigma$-fields and $\Lambda$-stopping times}\label{subsec:Meyer}
	
	\begin{definition}[Lenglart {\cite[Déf.~2, p.~502]{Lenglart1980}}, {\cite[Def.~2.1]{BankBesslich2019}}]\label{def:Meyer}
		A \emph{Meyer $\sigma$-field} is a $\sigma$-field $\Lambda$ on $\Omega\times[0,T]$ such that:
		\begin{enumerate}[label=\textup{(\roman*)}]
			\item $\Lambda$ is generated by some càdlàg processes;
			\item $\Lambda$ contains $\{\emptyset,\Omega\}\times\mathcal B([0,T])$;
			\item $\Lambda$ is stable under stopping at deterministic times: if $Z$ is $\Lambda$-measurable and $s\in[0,T]$, then $(\omega,t)\mapsto Z_{t\wedge s}(\omega)$ is $\Lambda$-measurable.
		\end{enumerate}
		A random time $S$ with values in $[0,T]\cup\{\infty\}$ is a \emph{$\Lambda$-stopping time} if $\llbracket S,\infty\llbracket\in\Lambda$. We write $\T^\Lambda$ for the set of $\Lambda$-stopping times with values in $[0,T]$, and, for $S\in\T^\Lambda$,
		\[
		\T^\Lambda_S:=\{\tau\in\T^\Lambda:\ \tau\ge S\},\qquad
		\Fcal^\Lambda_S:=\sigma\bigl(Z_S:\ Z\ \Lambda\text{-measurable}\bigr).
		\]
		For deterministic $t$, $\Fcal^\Lambda_t$ defines the filtration $\mathbb F^\Lambda=(\Fcal^\Lambda_t)_{t\in[0,T]}$ associated with $\Lambda$ \cite[Def.~2.3]{BankBesslich2019}.
	\end{definition}
	
	The predictable and the optional $\sigma$-fields of $\mathbb F$ are Meyer $\sigma$-fields; their stopping times are the predictable, respectively all, $\mathbb F$-stopping times, and $\Fcal^{\Pcal}_S=\Fcal_{S-}$, $\Fcal^{\Ocal}_S=\Fcal_S$ \cite[Ex.~2.6]{BankBesslich2019}. Conversely, a $\sigma$-field generated by càdlàg adapted processes which lies between $\Pcal(\mathbb F)$ and $\Ocal(\mathbb F)$ is a Meyer $\sigma$-field \cite[Th.~5]{Lenglart1980}, \cite[Th.~2.4]{BankBesslich2019}. Throughout the paper we work under the following assumption.
	
	\smallskip
	\noindent\textbf{(A$_\Lambda$)} $\Lambda$ is a Meyer $\sigma$-field on $\Omega\times[0,T]$ which is \emph{embedded}, i.e.
	\[
	\Pcal(\mathbb F)\subseteq\Lambda\subseteq\Ocal(\mathbb F).
	\]
	
	\smallskip
	Under (A$_\Lambda$), Bank and Besslich \cite[Lemma~3.1]{BankBesslich2019} show that $\Lambda$ is $\mathbb P$-complete and that
	\begin{equation}\label{eq:BB-embedded}
		\Fcal_{t-}\subseteq\Fcal^\Lambda_t\subseteq\Fcal_t,\qquad
		\bigcap_{s>t}\Fcal^\Lambda_s=\Fcal_t,\qquad
		\Pcal(\mathbb F^\Lambda)=\Pcal(\mathbb F).
	\end{equation}
	In particular, no right-continuity assumption on $\mathbb F^\Lambda$ is needed: its right-continuous regularization is $\mathbb F$ itself.
	
	\begin{example}[Meyer fields between the endpoints]\label{ex:Meyer-fields}
		\begin{enumerate}[label=(\alph*),leftmargin=*]
			\item $\Lambda=\Pcal(\mathbb F)$ and $\Lambda=\Ocal(\mathbb F)$ satisfy (A$_\Lambda$).
			\item Let $\tau$ be an $\mathbb F$-stopping time and let $\Lambda_\tau$ be the $\sigma$-field generated by $\Pcal(\mathbb F)$ and the càdlàg process $\1_{\llbracket\tau,T\rrbracket}$. Since $\Pcal(\mathbb F)$ is generated by the continuous adapted processes, $\Lambda_\tau$ is generated by càdlàg adapted processes and lies between $\Pcal(\mathbb F)$ and $\Ocal(\mathbb F)$, so it satisfies (A$_\Lambda$). Its stopping times include all predictable times and $\tau$. If $\tau$ is totally inaccessible, $\Lambda_\tau\ne\Pcal(\mathbb F)$. The interpretation is that of an agent who can react \emph{at} the event $\tau$ (a default, the arrival of a signal), but only \emph{after} any other surprise.
			\item More generally, for a family $\mathcal X$ of càdlàg adapted processes, the $\sigma$-field $\Lambda_{\mathcal X}:=\Pcal(\mathbb F)\vee\sigma(X:\ X\in\mathcal X)$ satisfies (A$_\Lambda$). Larger families give larger Meyer fields, so nested information structures $\Lambda_1\subseteq\Lambda_2$ arise naturally.
		\end{enumerate}
	\end{example}
	
	\begin{lemma}\label{lem:FLambdaS}
		Assume (A$_\Lambda$). Let $S,\theta\in\T^\Lambda$.
		\begin{enumerate}[label=\textup{(\alph*)}]
			\item $S$ is an $\mathbb F$-stopping time and $\Fcal_{S-}\subseteq\Fcal^\Lambda_S\subseteq\Fcal_S$. In particular $\Fcal^\Lambda_0=\Fcal_0$.
			\item $\{\theta\le S\}\in\Fcal^\Lambda_S$. If $S\le\theta$, then $\Fcal^\Lambda_S\subseteq\Fcal^\Lambda_\theta$ and $\{S=\theta\}\in\Fcal^\Lambda_S$.
			\item $S\wedge\theta,\ S\vee\theta\in\T^\Lambda$, and every deterministic $t\in[0,T]$ belongs to $\T^\Lambda$.
			\item \emph{(Pasting.)} Let $B\in\Fcal^\Lambda_S$ and $\tau,\tau'\in\T^\Lambda$ with $S\le\tau$ and $S\le\tau'$. Then $\tau_B:=\tau\1_B+\tau'\1_{B^c}\in\T^\Lambda$.
		\end{enumerate}
	\end{lemma}
	
	\begin{proof}
		(a) Since $\llbracket S,\infty\llbracket\in\Lambda\subseteq\Ocal(\mathbb F)$, the process $\1_{\llbracket S,\infty\llbracket}$ is optional. Its value at time $t$, namely $\1_{\{S\le t\}}$, is therefore $\Fcal_t$-measurable, so $S$ is an $\mathbb F$-stopping time.
		
		For the upper inclusion: if $Z$ is $\Lambda$-measurable, then $Z$ is optional, hence $Z_S$ is $\Fcal_S$-measurable; this gives $\Fcal^\Lambda_S\subseteq\Fcal_S$.
		
		For the lower inclusion: $\Fcal_{S-}=\sigma(Z_S:\ Z\ \Pcal(\mathbb F)\text{-measurable})$ \cite[Ch.~IV]{DellacherieMeyer1975}, and $\Pcal(\mathbb F)\subseteq\Lambda$; this gives $\Fcal_{S-}\subseteq\Fcal^\Lambda_S$.
		
		With $S=0$ and $\Fcal_{0-}=\Fcal_0$ we obtain $\Fcal^\Lambda_0=\Fcal_0$.
		
		(b) The process $\1_{\llbracket\theta,\infty\llbracket}$ is $\Lambda$-measurable, so its value at $S$, $\1_{\{\theta\le S\}}$, is $\Fcal^\Lambda_S$-measurable. Now let $S\le\theta$, so that $\{S=\theta\}=\{\theta\le S\}\in\Fcal^\Lambda_S$. By Lenglart's characterization \cite[p.~505]{Lenglart1980}, \cite[Rem.~2.7]{BankBesslich2019},
		\begin{equation}\label{eq:Lenglart-char}
			\Fcal^\Lambda_S=\bigl\{H\in\Fcal^\Lambda_\infty:\ S_H\in\T^\Lambda\bigr\},
			\qquad
			S_H:=S\1_H+\infty\1_{H^c}.
		\end{equation}
		Let $H\in\Fcal^\Lambda_S$. Since $S\le\theta$,
		\[
		\llbracket\theta_H,\infty\llbracket=\llbracket\theta,\infty\llbracket\cap\llbracket S_H,\infty\llbracket\in\Lambda,
		\]
		so $\theta_H\in\T^\Lambda$, and \eqref{eq:Lenglart-char} gives $H\in\Fcal^\Lambda_\theta$.
		
		(c) $\llbracket S\wedge\theta,\infty\llbracket$ is the union, and $\llbracket S\vee\theta,\infty\llbracket$ the intersection, of $\llbracket S,\infty\llbracket$ and $\llbracket\theta,\infty\llbracket$. For deterministic $t$, $\llbracket t,\infty\llbracket=\Omega\times[t,\infty)$ is predictable.
		
		(d) By \eqref{eq:Lenglart-char}, $S_B,S_{B^c}\in\T^\Lambda$. Because $S\le\tau$ on $B$ and $S\le\tau'$ on $B^c$,
		\[
		\llbracket\tau_B,\infty\llbracket
		=\bigl(\llbracket\tau,\infty\llbracket\cap\llbracket S_B,\infty\llbracket\bigr)
		\cup
		\bigl(\llbracket\tau',\infty\llbracket\cap\llbracket S_{B^c},\infty\llbracket\bigr)\in\Lambda. \qedhere
		\]
	\end{proof}

	\subsection{$\Lambda$-projections and $\Lambda$-supermartingales}\label{subsec:proj}
	
	We recall the section and projection theorems and El Karoui's decomposition of $\Lambda$-supermartingales. A measurable process $X$ is of class $(D^\Lambda)$ if $\{X_S:\ S\in\T^\Lambda\}$ is uniformly integrable.
	
	\begin{theorem}[Meyer section and projection theorems]\label{thm:section-projection}
		Assume (A$_\Lambda$).
		\begin{enumerate}[label=\textup{(\alph*)}]
			\item \emph{Section} \cite[Th.~2.8]{BankBesslich2019}. For every $B\in\Lambda$ and $\varepsilon>0$ there is a $\Lambda$-stopping time $S$ with $\llbracket S\rrbracket\subseteq B$ and $\mathbb P(S<\infty)\ge\mathbb P(\pi(B))-\varepsilon$, where $\pi(B)$ is the projection of $B$ on $\Omega$.
			\item \emph{Projection} \cite[Th.~8]{Lenglart1980}, \cite[Th.~2.11, Rem.~2.13]{BankBesslich2019}. Every measurable process $X$ which is nonnegative or of class $(D^\Lambda)$ has a $\Lambda$-projection ${}^{\Lambda}\!X$: the unique, up to indistinguishability, $\Lambda$-measurable process with ${}^{\Lambda}\!X_S=\mathbb E[X_S\,|\,\Fcal^\Lambda_S]$ for all $S\in\T^\Lambda$. The map $X\mapsto{}^{\Lambda}\!X$ is linear and monotone, and ${}^{\Lambda}(HX)=H\,{}^{\Lambda}\!X$ for bounded $\Lambda$-measurable $H$.
			\item \emph{Duality} \cite[Th.~2.14]{BankBesslich2019}. For every nonnegative measurable $X$ and every càdlàg, nondecreasing, $\Lambda$-measurable $K$ with $K_{0-}=0$,
			\[
			\mathbb E\int_{[0,T]}X_r\dd K_r=\mathbb E\int_{[0,T]}{}^{\Lambda}\!X_r\dd K_r .
			\]
		\end{enumerate}
		For $\Lambda=\Pcal(\mathbb F)$ and $\Lambda=\Ocal(\mathbb F)$, ${}^{\Lambda}\!X$ is the predictable, respectively optional, projection, denoted ${}^{\Pcal}\!X$ and ${}^{\Ocal}\!X$.
	\end{theorem}
	
	A $\Lambda$-measurable process $Z$ of class $(D^\Lambda)$ is a \emph{$\Lambda$-supermartingale} (resp.\ \emph{$\Lambda$-martingale}) if $Z_S\ge\mathbb E[Z_{S'}\,|\,\Fcal^\Lambda_S]$ (resp.\ $=$) for all $S\le S'$ in $\T^\Lambda$.
	
	\begin{theorem}[El Karoui {\cite[Prop.~2.26--2.27]{ElKaroui1981}}, {\cite[Prop.~2.26, 2.28]{BankBesslich2019}}]\label{thm:ElKaroui-decomp}
		Assume (A$_\Lambda$).
		\begin{enumerate}[label=\textup{(\alph*)}]
			\item Every $\Lambda$-martingale $M$ is làdlàg, $M_+$ is an $\mathbb F$-martingale, and $M={}^{\Lambda}(M_+)$.
			\item Every $\Lambda$-supermartingale $Z$ is làdlàg and has a unique decomposition
			\[
			Z=M-A-C_-,
			\]
			where $M$ is a $\Lambda$-martingale, $A$ is a predictable, càdlàg, nondecreasing process with $A_0=0$, and $C$ is a $\Lambda$-measurable, right-continuous, nondecreasing, purely discontinuous process with $C_{0-}=0$. Moreover
			\[
			\Delta A=Z_--{}^{\Pcal}Z,\qquad\Delta C=Z-{}^{\Lambda}(Z_+).
			\]
		\end{enumerate}
	\end{theorem}
	
	The decomposition of Theorem~\ref{thm:ElKaroui-decomp}(b) is the Meyer analogue of the Mertens decomposition. For $\Lambda=\Ocal(\mathbb F)$ it is the Mertens decomposition of strong optional supermartingales \cite[App.~I]{DellacherieMeyer1980}, used for irregular obstacles in \cite{Grigorova2017}. For $\Lambda=\Pcal(\mathbb F)$ it is the decomposition of predictable strong supermartingales used in \cite{Bouhadou2021}. In both cases $A$ carries the left jumps and $C$ the right jumps of $Z$.
	
	The following two lemmas describe the Meyer information at $\Lambda$-stopping times and the $\Lambda$-projection of a martingale.
	
	\begin{lemma}[$\Lambda$-projection of a martingale]\label{lem:proj-mart}
		Assume (A$_\Lambda$). Let $n$ be a square-integrable càdlàg $\mathbb F$-martingale and $M:={}^{\Lambda}n$. Then:
		\begin{enumerate}[label=\textup{(\alph*)}]
			\item $M_S=\mathbb E[n_T\,|\,\Fcal^\Lambda_S]$ for all $S\in\T^\Lambda$, and $M$ is a làdlàg $\Lambda$-martingale.
			\item $M_{t+}=n_t$ for all $t\in[0,T)$ and $M_{t-}=n_{t-}$ for all $t\in(0,T]$, up to evanescence. In particular $n-M=M_+-M$ on $[0,T)$ and $M-n_-=M-M_-$ on $(0,T]$. At the terminal time, $M_T=\mathbb E[n_T\,|\,\Fcal^\Lambda_T]$ may differ from $n_T$ when $\Fcal^\Lambda_T\subsetneq\Fcal_T$: for $\Lambda=\Pcal(\mathbb F)$ one has $M_T=n_{T-}$, while $n$ may jump at the deterministic time $T$.
			\item For $\mathbb P$-a.e.\ $\omega$, the set $\{t\in[0,T]:\ M_t(\omega)\ne n_t(\omega)\}$ is at most countable.
		\end{enumerate}
	\end{lemma}
	
	\begin{proof}
		(a) By optional sampling and $\Fcal^\Lambda_S\subseteq\Fcal_S$,
		\[
		M_S=\mathbb E[n_S\,|\,\Fcal^\Lambda_S]=\mathbb E\bigl[\mathbb E[n_T\,|\,\Fcal_S]\,\big|\,\Fcal^\Lambda_S\bigr]=\mathbb E[n_T\,|\,\Fcal^\Lambda_S].
		\]
		So $M$ is a $\Lambda$-martingale in the sense of Lenglart \cite{Lenglart1980}, and it is làdlàg by \cite[Prop.~2.28]{BankBesslich2019}.
		
		(b) By Lemma~\ref{lem:FLambdaS}(b)--(c), $(\Fcal^\Lambda_t)_{t\in[0,T]}$ is a filtration. By \cite[Lemma~3.1]{BankBesslich2019}, $\bigcap_{s>t}\Fcal^\Lambda_s=\Fcal_t$, and $\bigvee_{s<t}\Fcal^\Lambda_s=\Fcal_{t-}$ because $\Fcal_{s-}\subseteq\Fcal^\Lambda_s\subseteq\Fcal_s$.
		
		Fix $t$. Backward martingale convergence along $s\downarrow t$ gives
		\[
		M_{t+}=\lim_{s\downarrow t}\mathbb E[n_T\,|\,\Fcal^\Lambda_s]=\mathbb E[n_T\,|\,\Fcal_t]=n_t \quad\text{a.s.}
		\]
		Forward martingale convergence along $s\uparrow t$ gives
		\[
		M_{t-}=\mathbb E[n_T\,|\,\Fcal_{t-}]=n_{t-} \quad\text{a.s.}
		\]
		The processes $M_+$ and $n$ are càdlàg, and $M_-$ and $n_-$ are càglàd. Equality a.s.\ at every fixed $t$ therefore gives indistinguishability.
		
		(c) By (b), $M_t\ne n_t$ forces $M_t\ne M_{t+}$. A làdlàg path has at most countably many discontinuities.
	\end{proof}

	\subsection{Maximal inequalities and $\Lambda$-duality}\label{subsec:maximal}
	
	\begin{lemma}\label{lem:esssup-sup}
		Let $Y$ be $\Lambda$-measurable. Then $\sup_{t\in[0,T]}|Y_t|$ is a random variable, and
		\[
		\esssup_{S\in\T^\Lambda}|Y_S|=\sup_{t\in[0,T]}|Y_t|\quad\text{a.s.}
		\]
		In particular, if $Y,Y'$ are $\Lambda$-measurable and $Y_S\le Y'_S$ a.s.\ for every $S\in\T^\Lambda$, then $Y\le Y'$ up to evanescence.
	\end{lemma}
	
	\begin{proof}
		\emph{Measurability.} The probability space is complete, so the supremum of the measurable process $|Y|$ is measurable by the measurable-projection theorem.
		
		\emph{The inequality $\le$} is obvious.
		
		\emph{The inequality $\ge$.} Fix $c\in\mathbb Q_+$ and $\varepsilon>0$, and put
		\[
		G:=\{(\omega,t):|Y_t(\omega)|>c\}\in\Lambda .
		\]
		By the Meyer section theorem \cite[Th.~2.8]{BankBesslich2019}, there is a $\Lambda$-stopping time $S_\varepsilon$ with $\llbracket S_\varepsilon\rrbracket\subseteq G$ and $\mathbb P(S_\varepsilon<\infty)\ge\mathbb P(\sup_t|Y_t|>c)-\varepsilon$. Then $S:=S_\varepsilon\wedge T\in\T^\Lambda$, and $|Y_S|>c$ on $\{S_\varepsilon<\infty\}$. Hence
		\[
		\mathbb P\Bigl(\sup_t|Y_t|>c\ge\esssup_{S\in\T^\Lambda}|Y_S|\Bigr)\le\varepsilon .
		\]
		Letting $\varepsilon\downarrow0$ and taking the union over $c\in\mathbb Q_+$ gives the claim.
		
		\emph{The last statement.} Apply the result to $(Y-Y')^+$.
	\end{proof}
	
	\begin{lemma}[Doob's inequality for $\Lambda$-projections]\label{lem:Doob-Lambda}
		Let $X$ be a measurable process with $\mathbb E[\sup_{t\le T}|X_t|^2]<\infty$. Then
		\[
		\mathbb E\Bigl[\sup_{t\le T}\bigl|{}^{\Lambda}\!X_t\bigr|^2\Bigr]\le4\,\mathbb E\Bigl[\sup_{t\le T}|X_t|^2\Bigr].
		\]
	\end{lemma}
	
	\begin{proof}
		\emph{Reduction to a $\Lambda$-martingale.} Put $X^*:=\sup_{t\le T}|X_t|\in L^2$. By monotonicity of the $\Lambda$-projection, $|{}^{\Lambda}\!X|\le{}^{\Lambda}|X|\le{}^{\Lambda}(X^*)=:M$ up to evanescence. By Lemma~\ref{lem:proj-mart}(a),
		\[
		M_S=\mathbb E[X^*\,|\,\Fcal^\Lambda_S],\qquad S\in\T^\Lambda .
		\]
		It therefore suffices to prove $\mathbb E[(M^*)^2]\le4\,\mathbb E[(X^*)^2]$, where $M^*:=\sup_{t\le T}M_t$.
		
		\emph{Weak-type bound.} Let $c>0$ and $\varepsilon>0$. As in the proof of Lemma~\ref{lem:esssup-sup}, choose $S_\varepsilon\in\T^\Lambda\cup\{\infty\}$ with $\llbracket S_\varepsilon\rrbracket\subseteq\{M>c\}$ and $\mathbb P(S_\varepsilon<\infty)\ge\mathbb P(M^*>c)-\varepsilon$. The event $\{S_\varepsilon<\infty\}=\{S_\varepsilon\le S_\varepsilon\wedge T\}$ belongs to $\Fcal^\Lambda_{S_\varepsilon\wedge T}$: it is the value at $S_\varepsilon\wedge T$ of the $\Lambda$-measurable process $\1_{\llbracket S_\varepsilon,\infty\llbracket}$, as in Lemma~\ref{lem:FLambdaS}(b). Hence
		\[
		c\,\mathbb P(S_\varepsilon<\infty)\le\mathbb E\bigl[M_{S_\varepsilon\wedge T}\1_{\{S_\varepsilon<\infty\}}\bigr]
		=\mathbb E\bigl[X^*\1_{\{S_\varepsilon<\infty\}}\bigr]\le\mathbb E\bigl[X^*\1_{\{M^*>c\}}\bigr].
		\]
		Letting $\varepsilon\downarrow0$ gives
		\[
		c\,\mathbb P(M^*>c)\le\mathbb E[X^*\1_{\{M^*>c\}}].
		\]
		
		\emph{Strong-type bound.} For $k\in\mathbb N$, Fubini's theorem and the weak-type bound give
		\[
		\mathbb E[(M^*\wedge k)^2]=\int_0^k2c\,\mathbb P(M^*>c)\dd c\le2\,\mathbb E[X^*(M^*\wedge k)]\le2\|X^*\|_{L^2}\|M^*\wedge k\|_{L^2}.
		\]
		Divide by $\|M^*\wedge k\|_{L^2}$ and let $k\to\infty$.
	\end{proof}
	
	\begin{lemma}[$\Lambda$-duality]\label{lem:dual-Lambda}
		Let $K$ be a right-continuous, nondecreasing, $\Lambda$-measurable process with $K_{0-}=0$ and $K_T\in L^2$. Let $H$ be a measurable process with $\mathbb E[\sup_t|H_t|^2]<\infty$ and ${}^{\Lambda}\!H=0$. Then, for every $S\in\T^\Lambda$ and $G\in\Fcal^\Lambda_S$,
		\[
		\mathbb E\Bigl[\1_G\int_{[S,T[}H_r\dd K_r\Bigr]=0 .
		\]
		In particular, $\mathbb E\bigl[\int_{[S,T[}H_r\dd K_r\,\big|\,\Fcal^\Lambda_S\bigr]=0$.
	\end{lemma}
	
	\begin{proof}
		By \eqref{eq:Lenglart-char}, $S_G\in\T^\Lambda\cup\{\infty\}$. Hence $\1_G\1_{\llbracket S,T\llbracket}=\1_{\llbracket S_G,\infty\llbracket}\1_{\llbracket0,T\llbracket}$ is $\Lambda$-measurable, and
		\[
		{}^{\Lambda}\bigl(\1_G\1_{\llbracket S,T\llbracket}H^\pm\bigr)=\1_G\1_{\llbracket S,T\llbracket}\,{}^{\Lambda}(H^\pm).
		\]
		By \cite[Th.~2.14]{BankBesslich2019}, applied to the nonnegative processes $\1_G\1_{\llbracket S,T\llbracket}H^\pm$,
		\[
		\mathbb E\Bigl[\1_G\int_{[S,T[}H^\pm_r\dd K_r\Bigr]=\mathbb E\Bigl[\1_G\int_{[S,T[}{}^{\Lambda}(H^\pm)_r\dd K_r\Bigr].
		\]
		Both sides are finite, because $\mathbb E[\sup|H|\,K_T]<\infty$ by Cauchy--Schwarz. Subtracting the two identities and using ${}^{\Lambda}(H^+)-{}^{\Lambda}(H^-)={}^{\Lambda}H=0$ gives the result.
	\end{proof}

	\subsection{Obstacles and their upper envelopes}\label{subsec:obstacles}
	
	An \emph{obstacle} is a $\Lambda$-measurable process $\xi=(\xi_t)_{t\in[0,T]}$ with
	\[
	\xi^*:=\sup_{t\le T}|\xi_t|\in L^2 .
	\]
	Its left, right and two-sided upper envelopes are
	\begin{equation}\label{eq:envelopes}
		\xi^{\leftarrow}_t:=\limsup_{s\uparrow t,\,s<t}\xi_s,\qquad
		\xi^{\rightarrow}_t:=\limsup_{s\downarrow t,\,s>t}\xi_s,\qquad
		\bar\xi_t:=\xi_t\vee\xi^{\leftarrow}_t\vee\xi^{\rightarrow}_t ,
	\end{equation}
	with the conventions $\xi^{\leftarrow}_0:=\xi_0$ and $\xi^{\rightarrow}_T:=\xi_T$. These processes have the following measurability properties:
	\begin{itemize}[leftmargin=*]
		\item $\xi^{\leftarrow}$ is $\Pcal(\mathbb F)$-measurable, by \cite[Rem.~2.27]{BankBesslich2019} and Lemma~\ref{lem:FLambdaS}(a);
		\item $\xi^{\rightarrow}$ and $\bar\xi$ are progressively measurable.
	\end{itemize}
	The process $\bar\xi$ is the upper semicontinuous envelope of the paths of $\xi$. If $Y\ge\xi$ is làdlàg, then
	\[
	Y_-\ge\xi^{\leftarrow},\qquad Y_+\ge\xi^{\rightarrow},
	\]
	so $Y_t\ge\bar\xi_t$ at every continuity point $t$ of $Y$.
	
	We shall use the $\Lambda$-martingale
	\begin{equation}\label{eq:Lxi}
		L^\xi:={}^{\Lambda}\bigl(\mathbb E[\xi^*\,|\,\Fcal_\cdot]\bigr),\qquad L^\xi_S=\mathbb E[\xi^*\,|\,\Fcal^\Lambda_S]\quad(S\in\T^\Lambda).
	\end{equation}
	Since $\xi_S$ is $\Fcal^\Lambda_S$-measurable and $|\xi_S|\le\xi^*$, we have $|\xi_S|\le L^\xi_S$. Lemma~\ref{lem:esssup-sup} upgrades this to $|\xi|\le L^\xi$ up to evanescence, and Lemma~\ref{lem:Doob-Lambda} gives $\mathbb E[\sup_t|L^\xi_t|^2]\le4\,\mathbb E[(\xi^*)^2]$.

	\subsection{BSDEs in a general filtration}\label{subsec:BSDE}
	
	The driver of all backward equations in this paper satisfies the following assumption.
	
	\smallskip
	\noindent\textbf{(A$_f$)} The driver $f:\Omega\times[0,T]\times\mathbb R\times\mathbb R^d\to\mathbb R$ is $\Pcal(\mathbb F)\otimes\mathcal B(\mathbb R)\otimes\mathcal B(\mathbb R^d)$-measurable. There is a constant $L\ge0$ such that
	\[
	|f(t,y,z)-f(t,y',z')|\le L\bigl(|y-y'|+|z-z'|\bigr),
	\qquad
	\mathbb E\int_0^T|f(t,0,0)|^2\dd t<\infty .
	\]
	We put
	\[
	\beta:=2L+L^2 .
	\]
	For a stopping time $\tau$ we write $f^\tau(t,y,z):=\1_{\{t\le\tau\}}f(t,y,z)$. This driver again satisfies (A$_f$), since $\llbracket0,\tau\rrbracket\in\Pcal(\mathbb F)$.
	
	\begin{proposition}\label{prop:BSDE-general}
		Assume (A$_f$). Let $\tau$ be an $\mathbb F$-stopping time with $\tau\le T$, and let $X\in L^2(\Fcal_\tau)$. There is a unique triple $(y,z,n)\in\Scal^2\times\Hcal^2\times\Mcal^2_\perp$ such that, a.s., for all $t\in[0,T]$,
		\begin{equation}\label{eq:BSDE-general}
			y_t=X+\int_t^T f^\tau(r,y_r,z_r)\dd r-\int_t^T z_r\dd W_r-(n_T-n_t).
		\end{equation}
		Moreover $y_t=X$, $z_t=0$ and $n_t=n_\tau$ for $t\ge\tau$. The process
		\[
		y-n=y_0-\int_0^{\cdot}f^\tau(r,y_r,z_r)\dd r+\int_0^{\cdot}z_r\dd W_r
		\]
		is continuous, hence predictable.
		
		For an $\mathbb F$-stopping time $S\le\tau$ we write $\Ecal^f_{S,\tau}[X]:=y_S$.
	\end{proposition}
	
	\begin{proof}
		Existence and uniqueness for Lipschitz drivers in a general filtration with a Brownian motion $W$ are due to El Karoui and Huang \cite{ElKarouiHuang1997}; see also \cite{Baadi2017}. The orthogonal martingale arises from the Kunita--Watanabe decomposition \cite{Ansel}.
		
		For the stopping property: the triple $(X\1_{\llbracket\tau,T\rrbracket}+y\1_{\llbracket0,\tau\llbracket},\,z\1_{\llbracket0,\tau\rrbracket},\,n^\tau)$ also solves \eqref{eq:BSDE-general}, because $X$ is $\Fcal_\tau$-measurable and $f^\tau=0$ on $\rrbracket\tau,T\rrbracket$. Uniqueness then gives the claim.
		
		The last formula is \eqref{eq:BSDE-general} rewritten forward from $0$, using $n_0=0$. Since $y_r=y_{r-}$ except for countably many $r$, it does not matter whether the driver is evaluated at $y_r$ or at $y_{r-}$.
	\end{proof}
	
	\begin{proposition}[Linearization, comparison, stability]\label{prop:linearization}
		Let $f,f'$ satisfy (A$_f$) with the same $L$. Let $\tau\le T$ be a stopping time and $X,X'\in L^2(\Fcal_\tau)$. Let $(y,z,n)$ and $(y',z',n')$ be the solutions of \eqref{eq:BSDE-general} with data $(f,X)$ and $(f',X')$. Put
		\[
		\delta y:=y'-y,\qquad \delta X:=X'-X,\qquad g_r:=f'(r,y_r,z_r)-f(r,y_r,z_r).
		\]
		Then there exist progressively measurable processes $a$ and $b$, with $|a|\le L$ and $|b|\le L$, such that for every stopping time $S\le\tau$, writing $\Gamma^S_r:=\exp\bigl(\int_S^r a_u\dd u\bigr)\,\mathcal E\bigl(\int_S^\cdot b_u\dd W_u\bigr)_r$,
		\begin{equation}\label{eq:linear-rep}
			\delta y_S=\mathbb E\Bigl[\Gamma^S_\tau\,\delta X+\int_S^\tau\Gamma^S_r\,g_r\dd r\ \Big|\ \Fcal_S\Bigr].
		\end{equation}
		Consequently:
		\begin{enumerate}[label=\textup{(\roman*)}]
			\item \emph{(Comparison.)} If $X\le X'$ a.s.\ and $g\ge0$ $\dd\mathbb P\otimes\dd r$-a.e.\ on $\llbracket0,\tau\rrbracket$, then $y_S\le y'_S$ a.s.
			\item \emph{(Stability.)} We have
			\[
			|\delta y_S|^2\le 2e^{\beta T}\,\mathbb E\Bigl[|\delta X|^2+T\int_S^\tau|g_r|^2\dd r\ \Big|\ \Fcal_S\Bigr].
			\]
			If $f=f'$, the bound improves to $|\delta y_S|^2\le e^{\beta T}\mathbb E[|\delta X|^2\,|\,\Fcal_S]$.
		\end{enumerate}
	\end{proposition}
	
	\begin{proof}
		\emph{Coefficients.} Define
		\[
		a_r:=\frac{f'(r,y'_r,z'_r)-f'(r,y_r,z'_r)}{\delta y_r}\,\1_{\{\delta y_r\neq0\}},
		\]
		and
		\[
		b_r:=\frac{f'(r,y_r,z'_r)-f'(r,y_r,z_r)}{|\delta z_r|^2}\,\delta z_r\,\1_{\{\delta z_r\neq0\}},
		\]
		so that
		\[
		f'(r,y'_r,z'_r)-f(r,y_r,z_r)=a_r\delta y_r+b_r\cdot\delta z_r+g_r .
		\]
		Both $a$ and $b$ are bounded by $L$. The process $\Gamma:=\Gamma^0$ is continuous and positive, and it satisfies
		\[
		\dd\Gamma=\Gamma(a\dd r+b\cdot\dd W),
		\]
		with $\mathbb E[\sup_{r\le T}\Gamma_r^p]<\infty$ for every $p\ge1$.
		
		\emph{Product rule.} We have
		\[
		\dd\delta y=-(a\delta y+b\cdot\delta z+g)\dd r+\delta z\dd W+\dd\delta n .
		\]
		Itô's product rule (with $\Gamma$ continuous) gives
		\[
		\dd(\Gamma\delta y)=\Gamma\dd\delta y+\delta y_-\dd\Gamma+\dd[\Gamma,\delta y].
		\]
		Here
		\[
		[\Gamma,\delta y]=\int\Gamma b\cdot\delta z\dd r+\int\Gamma b\cdot\dd[W,\delta n]=\int\Gamma b\cdot\delta z\dd r,
		\]
		since $\delta n\in\Mcal^2_\perp$ implies $[W,\delta n]=0$. Since $\delta y_-=\delta y$ $\dd r$-a.e., the terms in $a$ and $b\cdot\delta z$ cancel and
		\[
		\dd(\Gamma\delta y)=-\Gamma g\dd r+\dd\mathcal L,
		\qquad
		\mathcal L:=\int\Gamma(\delta z+\delta y_-b)\dd W+\int\Gamma\dd\delta n .
		\]
		By the Burkholder--Davis--Gundy inequality,
		\[
		\mathbb E\bigl[[\mathcal L]_T^{1/2}\bigr]\le C\,\mathbb E\Bigl[\sup\Gamma\cdot\Bigl(\Bigl(\int_0^T|\delta z|^2\Bigr)^{1/2}+L\sqrt T\sup|\delta y|+[\delta n]_T^{1/2}\Bigr)\Bigr]<\infty,
		\]
		by Cauchy--Schwarz. Hence $\mathcal L$ is a uniformly integrable martingale. Integrating from $S$ to $\tau$, taking $\mathbb E[\,\cdot\,|\,\Fcal_S]$ and dividing by $\Gamma_S>0$ gives \eqref{eq:linear-rep}.
		
		\emph{(i)} This is immediate from \eqref{eq:linear-rep}, since $\Gamma^S>0$.
		
		\emph{(ii)} We first bound the conditional second moment of $\Gamma^S_r$ for $S\le r\le\tau$:
		\[
		(\Gamma^S_r)^2\le e^{2L(r-S)}\,\exp\Bigl(2\!\int_S^r b\dd W-\!\int_S^r|b|^2\dd u\Bigr)
		=e^{2L(r-S)}\,\mathcal E\Bigl(\int_S^\cdot 2b\dd W\Bigr)_r\exp\Bigl(\int_S^r|b|^2\dd u\Bigr).
		\]
		The stochastic exponential of $2b$ is a true martingale by Novikov's criterion, and $|b|^2\le L^2$. Hence
		\[
		\mathbb E\bigl[(\Gamma^S_r)^2\,\big|\,\Fcal_S\bigr]\le e^{\beta(r-S)}\le e^{\beta T}.
		\]
		Apply the elementary inequality $(u+v)^2\le 2u^2+2v^2$ to \eqref{eq:linear-rep}. For the first term, use the conditional Cauchy--Schwarz inequality on $\Omega$. For the second term, use the conditional Cauchy--Schwarz inequality on $\Omega\times[S,\tau]$ with the measure $\dd\mathbb P\otimes\dd r$, which gives the factor $\mathbb E[\int_S^\tau(\Gamma^S_r)^2\dd r\,|\,\Fcal_S]\le Te^{\beta T}$. This proves the general bound. If $f=f'$, then $g=0$, and the factor $2$ is not needed.
	\end{proof}

	\subsection{The Gal'chouk--Lenglart formula}\label{subsec:GL}
	
	A \emph{strong optional semimartingale} is a process of the form $X=X_0+M+V+B$, where $M$ is a càdlàg local martingale, $V$ is a càdlàg adapted process of finite variation, and $B$ is a left-continuous, adapted, purely discontinuous process of finite variation with $B_0=0$. Such a process is làdlàg, $\Delta X=\Delta M+\Delta V$ and $\Delta_+X=\Delta_+B$. Optional strong supermartingales are of this form by the Mertens decomposition \cite[App.~I]{DellacherieMeyer1980}.
	
	\begin{theorem}[Gal'chouk--Lenglart \cite{Galchouk1981,Lenglart1980}]\label{thm:GL}
		Let $X=(X^1,\dots,X^k)$ be a vector of strong optional semimartingales with decompositions $X^j=X^j_0+M^j+V^j+B^j$, and let $F\in C^{1,2}([0,T]\times\mathbb R^k)$. Then, a.s., for all stopping times $\sigma\le\rho\le T$,
		\[
		\begin{aligned}
			F(\rho,X_\rho)={}&F(\sigma,X_\sigma)+\int_\sigma^\rho\partial_tF(r,X_r)\dd r
			+\sum_j\int_{]\sigma,\rho]}\partial_jF(r,X_{r-})\dd(V^j+M^j)_r\\
			&+\frac12\sum_{j,l}\int_{]\sigma,\rho]}\partial_{jl}F(r,X_{r-})\dd\langle M^{j,c},M^{l,c}\rangle_r\\
			&+\sum_{\sigma<r\le\rho}\Bigl[F(r,X_r)-F(r,X_{r-})-\sum_j\partial_jF(r,X_{r-})\Delta X^j_r\Bigr]\\
			&+\sum_j\int_{[\sigma,\rho[}\partial_jF(r,X_r)\dd B^j_{r+}
			+\sum_{\sigma\le r<\rho}\Bigl[F(r,X_{r+})-F(r,X_r)-\sum_j\partial_jF(r,X_r)\Delta_+X^j_r\Bigr],
		\end{aligned}
		\]
		where $\int_{[\sigma,\rho[}H_r\dd B_{r+}:=\sum_{\sigma\le r<\rho}H_r\Delta_+B_r$. See also \cite[Th.~A.3]{Grigorova2017} for this form of the statement.
	\end{theorem}

	\section{The $\Lambda$-nonlinear expectation}\label{sec:Lambda-expectation}
	
	This section builds the nonlinear evaluation on which everything else rests. The natural candidate, the $f$-expectation $\Ecal^f_{S,\tau}[X]$ evaluated at a $\Lambda$-stopping time $S$, does \emph{not} work. It is $\Fcal_S$-measurable but in general not $\Fcal^\Lambda_S$-measurable, so the family $S\mapsto\Ecal^f_{S,\tau}[X]$ is not a $\T^\Lambda$-system in the sense of El Karoui \cite{ElKaroui1981} and Bank--Besslich \cite[Def.~2.25]{BankBesslich2019}, and it cannot be aggregated into a $\Lambda$-measurable process. We therefore project onto the information available at $S$ \emph{in the Meyer chronology} and show three things about the resulting operator $\Ecal^{f,\Lambda}$:
	\begin{itemize}[leftmargin=*]
		\item it is generated by a backward equation of a new type, the \emph{$\Lambda$-BSDE} \eqref{eq:LambdaBSDE};
		\item it is monotone, local and $L^2$-stable;
		\item it is time consistent along $\T^\Lambda$.
	\end{itemize}
	Time consistency is the non-trivial part. It rests on the fact that projecting a value onto $\Fcal^\Lambda_\theta$ amounts to adding one jump, at $\theta$, of a martingale strongly orthogonal to $W$ (Theorem~\ref{thm:Lambda-expectation}(iv)).
	
	Throughout this section, (A$_\Lambda$) and (A$_f$) are in force. We denote by $\mathcal D^{2,\Lambda}$ the space of $\Lambda$-measurable processes $Y$ with $\sup_{S\in\T^\Lambda}\mathbb E|Y_S|^2<\infty$.
	
	\subsection{Definition of $\Ecal^{f,\Lambda}$ and the $\Lambda$-BSDE}
	
	\begin{definition}\label{def:Lambda-expectation}
		Assume (A$_\Lambda$) and (A$_f$). Let $\tau\le T$ be an $\mathbb F$-stopping time, $S\in\T^\Lambda$ with $S\le\tau$, and $X\in L^2(\Fcal_\tau)$. The \emph{$\Lambda$-nonlinear expectation} of $X$ at $S$ is
		\begin{equation}\label{eq:def-ELambda}
			\Ecal^{f,\Lambda}_{S,\tau}[X]:=\mathbb E\bigl[\Ecal^f_{S,\tau}[X]\ \big|\ \Fcal^\Lambda_S\bigr].
		\end{equation}
	\end{definition}
	
	The definition is the only one that is compatible with the Meyer chronology. It is $\Fcal^\Lambda_S$-measurable, it coincides with $\Ecal^f_{S,\tau}[X]$ whenever the latter is already $\Fcal^\Lambda_S$-measurable, and for $f\equiv0$ it reduces to $\mathbb E[X\,|\,\Fcal^\Lambda_S]$, the value at $S$ of the $\Lambda$-martingale ${}^{\Lambda}(\mathbb E[X\,|\,\Fcal_\cdot])$. The next result shows that $\Ecal^{f,\Lambda}$ is itself generated by a backward equation.
	
	\begin{proposition}[The $\Lambda$-BSDE]\label{prop:LambdaBSDE}
		Assume (A$_\Lambda$) and (A$_f$). Let $\tau\le T$ be an $\mathbb F$-stopping time and $X\in L^2(\Fcal_\tau)$.
		\begin{enumerate}[label=\textup{(\alph*)}]
			\item There is a unique triple $(Y,Z,N)\in\mathcal D^{2,\Lambda}\times\Hcal^2\times\Mcal^2_\perp$ such that, up to indistinguishability on $[0,T]$,
			\begin{equation}\label{eq:LambdaBSDE}
				Y_t=X+\int_t^T f^\tau(r,Y_r,Z_r)\dd r-\int_t^T Z_r\dd W_r-\bigl(N_T-{}^{\Lambda}\!N_t\bigr).
			\end{equation}
			\item It is given by
			\[
			Y={}^{\Lambda}y=(y-n)+{}^{\Lambda}n,\qquad Z=z,\qquad N=n,
			\]
			where $(y,z,n)$ solves \eqref{eq:BSDE-general}. In particular, for every $S\in\T^\Lambda$ with $S\le\tau$,
			\[
			Y_S=\Ecal^{f,\Lambda}_{S,\tau}[X],
			\]
			so $Y$ aggregates the family $(\Ecal^{f,\Lambda}_{S,\tau}[X])_{S\in\T^\Lambda,\,S\le\tau}$.
			\item $Y$ is a làdlàg $\Lambda$-semimartingale with $Y_+=y$ on $[0,T)$ and $Y_-=y_-$ on $(0,T]$. Its jumps are
			\[
			Y_+-Y=n-{}^{\Lambda}n,\qquad Y-Y_-={}^{\Lambda}n-n_- .
			\]
			For $S\le S'$ in $\T^\Lambda$ we have
			\begin{equation}\label{eq:LambdaBSDE-ST}
				Y_S=Y_{S'}+\int_S^{S'}f^\tau(r,Y_r,Z_r)\dd r-\int_S^{S'}Z_r\dd W_r-\bigl({}^{\Lambda}\!N_{S'}-{}^{\Lambda}\!N_S\bigr).
			\end{equation}
		\end{enumerate}
	\end{proposition}
	
	\begin{proof}
		\emph{Existence.} By Proposition~\ref{prop:BSDE-general}, $y-n$ is continuous and adapted, hence $\Lambda$-measurable, and it is of class $(D^\Lambda)$ since $\sup|y|+\sup|n|\in L^2$. So ${}^{\Lambda}(y-n)=y-n$ and
		\[
		Y:={}^{\Lambda}y=(y-n)+{}^{\Lambda}n .
		\]
		For every $S\in\T^\Lambda$, Jensen's inequality gives $|Y_S|^2\le\mathbb E[\sup|y|^2\,|\,\Fcal^\Lambda_S]$, so $Y\in\mathcal D^{2,\Lambda}$.
		
		By Lemma~\ref{lem:proj-mart}(c), $y_r=Y_r$ for all but countably many $r$, a.s. Hence
		\[
		\int_t^T f^\tau(r,y_r,z_r)\dd r=\int_t^T f^\tau(r,Y_r,z_r)\dd r
		\quad\text{for all }t, \text{ a.s.}
		\]
		Subtracting $n_t$ from both sides of \eqref{eq:BSDE-general} and adding ${}^{\Lambda}n_t$ yields \eqref{eq:LambdaBSDE} with $(Z,N)=(z,n)$.
		
		For $S\in\T^\Lambda$, $S\le\tau$, the projection property gives $Y_S=\mathbb E[y_S\,|\,\Fcal^\Lambda_S]=\Ecal^{f,\Lambda}_{S,\tau}[X]$.
		
		\emph{Uniqueness.} Let $(Y',Z',N')$ be a solution in $\mathcal D^{2,\Lambda}\times\Hcal^2\times\Mcal^2_\perp$, and put
		\[
		y':=Y'-{}^{\Lambda}\!N'+N'.
		\]
		By \eqref{eq:LambdaBSDE},
		\[
		y'_t=X+\int_t^Tf^\tau(r,Y'_r,Z'_r)\dd r-\int_t^TZ'_r\dd W_r-(N'_T-N'_t),
		\]
		which is càdlàg and adapted. Moreover:
		\begin{itemize}[leftmargin=*]
			\item $\mathbb E\int_0^T|Y'_r|^2\dd r\le T\sup_{S\in\T^\Lambda}\mathbb E|Y'_S|^2<\infty$, so the driver term is in $L^2$ and $y'\in\Scal^2$ by Doob's inequality;
			\item by Lemma~\ref{lem:proj-mart}(c) applied to $N'$, $Y'_r=y'_r$ for all but countably many $r$.
		\end{itemize}
		Hence $(y',Z',N')$ solves \eqref{eq:BSDE-general}. By uniqueness in Proposition~\ref{prop:BSDE-general}, $(y',Z',N')=(y,z,n)$, and therefore
		\[
		Y'=y-n+{}^{\Lambda}n=Y.
		\]
		
		\emph{(c)} $Y$ is the sum of the continuous semimartingale $y-n$ and the $\Lambda$-martingale ${}^{\Lambda}n$, hence a $\Lambda$-semimartingale in the sense of Lenglart \cite{Lenglart1980}. The identities for $Y_\pm$ and for the jumps follow from Lemma~\ref{lem:proj-mart}(b). Finally, \eqref{eq:LambdaBSDE-ST} is the difference of \eqref{eq:LambdaBSDE} taken at $S$ and at $S'$.
	\end{proof}
	
	\begin{remark}[Structure of the $\Lambda$-BSDE]\label{rem:structure-LambdaBSDE}
		Equation \eqref{eq:LambdaBSDE} differs from a classical BSDE only through the term ${}^{\Lambda}\!N_t$ in place of $N_t$, and three readings of it are useful.
		\begin{itemize}[leftmargin=*]
			\item \emph{Position of $Y$.} By Lemma~\ref{lem:proj-mart}, $Y_-=y_-$ is the predictable value and $Y_+=y$ the optional value. The Meyer value $Y$ interpolates between predictable and optional \emph{information}, but it need not lie pointwise between $Y_-$ and $Y_+$. For instance, if $n$ jumps at a deterministic time $t_0$ from $0$ to $X$, with $X$ uniform on $\{-3,-1,1,3\}$, and $\Fcal^\Lambda_{t_0}$ reveals only the sign of $X$, then ${}^{\Lambda}n_{t_0}=2\operatorname{sgn}(X)$, which equals $2$ on $\{X=1\}$, while $n_{t_0-}=0$ and $n_{t_0}=1$.

			\item \emph{Which value is chosen.} At a jump time of $n$ the value is selected by the Meyer information:
			\[
			Y_t=y_{t-}+\bigl({}^{\Lambda}n_t-n_{t-}\bigr)=y_t-\bigl(n_t-{}^{\Lambda}n_t\bigr).
			\]
			\item \emph{Optional lift.} The process $\widetilde Y:=Y+(N-{}^{\Lambda}N)=y$ is optional and càdlàg. This is the device used in Section~\ref{sec:Ito-Mertens} to transfer the Gal'chouk--Lenglart formula to the Meyer setting.
		\end{itemize}
	\end{remark}
	
	\subsection{Properties of $\Ecal^{f,\Lambda}$}
	
	\begin{theorem}\label{thm:Lambda-expectation}
		Assume (A$_\Lambda$) and (A$_f$). Let $S,\theta\in\T^\Lambda$ and let $\tau,\tau'\le T$ be $\mathbb F$-stopping times with $S\le\theta\le\tau$ and $S\le\tau'$. Let $X,X'\in L^2(\Fcal_\tau)$. Then:
		\begin{enumerate}[label=\textup{(\roman*)}]
			\item \emph{(Monotonicity and comparison.)} Let $f'$ satisfy (A$_f$). If $X\le X'$ and $f(r,y_r,z_r)\le f'(r,y_r,z_r)$ $\dd\mathbb P\otimes\dd r$-a.e.\ on $\llbracket0,\tau\rrbracket$, where $(y,z)$ is the solution for $(f,X)$, then $\Ecal^{f,\Lambda}_{S,\tau}[X]\le\Ecal^{f',\Lambda}_{S,\tau}[X']$.
			\item \emph{($L^2$-stability.)} With $g$ as in Proposition~\ref{prop:linearization},
			\[
			\bigl|\Ecal^{f',\Lambda}_{S,\tau}[X']-\Ecal^{f,\Lambda}_{S,\tau}[X]\bigr|^2
			\le2e^{\beta T}\,\mathbb E\Bigl[|X'-X|^2+T\int_S^\tau|g_r|^2\dd r\ \Big|\ \Fcal^\Lambda_S\Bigr].
			\]
			In particular, for $f=f'$,
			\[
			|\Ecal^{f,\Lambda}_{S,\tau}[X']-\Ecal^{f,\Lambda}_{S,\tau}[X]|^2\le e^{\beta T}\mathbb E[|X'-X|^2\,|\,\Fcal^\Lambda_S].
			\]
			\item \emph{(Locality.)} Let $B\in\Fcal^\Lambda_S$ and $X''\in L^2(\Fcal_{\tau'})$. With $\tau_B:=\tau\1_B+\tau'\1_{B^c}$,
			\[
			\Ecal^{f,\Lambda}_{S,\tau_B}\bigl[X\1_B+X''\1_{B^c}\bigr]=\1_B\,\Ecal^{f,\Lambda}_{S,\tau}[X]+\1_{B^c}\,\Ecal^{f,\Lambda}_{S,\tau'}[X''].
			\]
			If $\tau,\tau'\in\T^\Lambda$, then $\tau_B\in\T^\Lambda$.
			\item \emph{(Time consistency.)}
			\[
			\Ecal^{f,\Lambda}_{S,\theta}\bigl[\Ecal^{f,\Lambda}_{\theta,\tau}[X]\bigr]=\Ecal^{f,\Lambda}_{S,\tau}[X].
			\]
			More precisely, let $(y,z,n)$ solve \eqref{eq:BSDE-general} with data $(f,X)$, let $\eta:=\Ecal^{f,\Lambda}_{\theta,\tau}[X]$, and let $\tilde y$ be the first component of the solution with data $(f^\theta,\eta)$. Then
			\begin{equation}\label{eq:pre-theta}
				\tilde y_t=y_t\ \text{on }\{t<\theta\},
				\qquad
				\tilde y_\theta=\eta=y_\theta-D,
				\qquad
				D:=y_\theta-\mathbb E[y_\theta\,|\,\Fcal^\Lambda_\theta].
			\end{equation}
			\item \emph{(Nested Meyer fields.)} Let $\Lambda_1\subseteq\Lambda_2$ both satisfy (A$_\Lambda$), and let $S\in\T^{\Lambda_1}$, $S\le\tau$. Then $S\in\T^{\Lambda_2}$ and
			\[
			\Ecal^{f,\Lambda_1}_{S,\tau}[X]=\mathbb E\bigl[\Ecal^{f,\Lambda_2}_{S,\tau}[X]\ \big|\ \Fcal^{\Lambda_1}_S\bigr].
			\]
			\item \emph{(Endpoints.)} For $\Lambda=\Ocal(\mathbb F)$,
			\[
			\Ecal^{f,\Lambda}_{S,\tau}[X]=\Ecal^f_{S,\tau}[X]=y_S .
			\]
			For $\Lambda=\Pcal(\mathbb F)$, $S$ is predictable and
			\[
			\Ecal^{f,\Lambda}_{S,\tau}[X]=y_{S-},
			\]
			with $y_{0-}:=y_0$.
		\end{enumerate}
	\end{theorem}
	
	\begin{proof}
		\emph{(i)--(ii)} Proposition~\ref{prop:linearization} holds conditionally on $\Fcal_S$. Take $\mathbb E[\,\cdot\,|\,\Fcal^\Lambda_S]$, use $\Fcal^\Lambda_S\subseteq\Fcal_S$ (Lemma~\ref{lem:FLambdaS}(a)) and, for (ii), the conditional Jensen inequality.
		
		\emph{(iii)} Let $(y,z,n)$, $(y'',z'',n'')$ and $(\hat y,\hat z,\hat n)$ be the solutions with data $(f^\tau,X)$, $(f^{\tau'},X'')$ and $(f^{\tau_B},X\1_B+X''\1_{B^c})$. Since $B\in\Fcal^\Lambda_S\subseteq\Fcal_S$, the processes
		\[
		\1_B\1_{\rrbracket S,T\rrbracket}
		\quad\text{and}\quad
		\1_{B^c}\1_{\rrbracket S,T\rrbracket}
		\]
		are predictable. On $\rrbracket S,T\rrbracket$ the driver splits as
		\[
		f^{\tau_B}(r,\cdot)=\1_Bf^\tau(r,\cdot)+\1_{B^c}f^{\tau'}(r,\cdot),
		\]
		so the triple
		\[
		\Bigl(\1_By+\1_{B^c}y'',\ \1_Bz+\1_{B^c}z'',\ \1_B(n-n_{S})+\1_{B^c}(n''-n''_{S})\Bigr)
		\quad\text{on }\llbracket S,T\rrbracket
		\]
		solves the equation for $(f^{\tau_B},X\1_B+X''\1_{B^c})$ on $\llbracket S,T\rrbracket$. Uniqueness on $\llbracket S,T\rrbracket$ (the same proof as in Proposition~\ref{prop:BSDE-general}) gives
		\[
		\hat y_S=\1_By_S+\1_{B^c}y''_S .
		\]
		Taking $\mathbb E[\,\cdot\,|\,\Fcal^\Lambda_S]$ and using $B\in\Fcal^\Lambda_S$ yields the identity. The last claim is Lemma~\ref{lem:FLambdaS}(d).
		
		\emph{(iv)} The proof has four steps.
		
		\emph{Step 1: $D$ is orthogonal to $\Fcal_{\theta-}$.} By construction $\eta=\mathbb E[y_\theta\,|\,\Fcal^\Lambda_\theta]$, hence $\mathbb E[D\,|\,\Fcal^\Lambda_\theta]=0$. Since $\Fcal_{\theta-}\subseteq\Fcal^\Lambda_\theta$ (Lemma~\ref{lem:FLambdaS}(a)), also $\mathbb E[D\,|\,\Fcal_{\theta-}]=0$.
		
		\emph{Step 2: a one-jump martingale.} Set $m_t:=D\1_{\{\theta\le t\}}$, $t\in[0,T]$. Then $m$ is càdlàg, adapted and square integrable. Let $s<t$ and $A\in\Fcal_s$. The set $A\cap\{s<\theta\}\cap\{\theta\le t\}$ belongs to $\Fcal_{\theta-}$: the set $A\cap\{s<\theta\}$ is a generator of $\Fcal_{\theta-}$, and $\theta$ is $\Fcal_{\theta-}$-measurable. Hence, by Step~1,
		\[
		\mathbb E\bigl[(m_t-m_s)\1_A\bigr]=\mathbb E\bigl[D\,\1_{A\cap\{s<\theta\le t\}}\bigr]=0,
		\]
		so $m$ is a martingale. Also $m_0=\mathbb E[m_T\,|\,\Fcal_0]=\mathbb E[D\,|\,\Fcal_0]=0$, because $\Fcal_0\subseteq\Fcal_{\theta-}$. Finally, $m$ has finite variation and $W$ is continuous, so $[m,W^i]=0$. Therefore $m\in\Mcal^2_\perp$.
		
		\emph{Step 3: the solution with terminal value $\eta$.} Put
		$$
		\hat z:=z\1_{\llbracket0,\theta\rrbracket},\qquad
		\hat n:=(n-m)^\theta .
		$$
		For $t<\theta$ we have $m_t=0$ and $m_\theta=D$, hence $(n-m)_\theta-(n-m)_t=n_\theta-n_t-D$. Since $y_\theta=\eta+D$, \eqref{eq:BSDE-general} written between $t$ and $\theta$ gives
		\[
		\hat y_t=\eta+\int_t^\theta f(r,\hat y_r,\hat z_r)\dd r-\int_t^\theta\hat z_r\dd W_r-(\hat n_\theta-\hat n_t).
		\]
		Here we used $\hat y_r=y_r$ for $r<\theta$, so the driver is unchanged $\dd r$-a.e. Since $\hat n\in\Mcal^2_\perp$, uniqueness in Proposition~\ref{prop:BSDE-general} (with $\tau$ replaced by $\theta$) gives $\tilde y=\hat y$. This proves \eqref{eq:pre-theta}.
		
		\emph{Step 4: projection at $S$.} Since $S\le\theta$, \eqref{eq:pre-theta} gives
		\[
		\tilde y_S=y_S-D\1_{\{S=\theta\}}.
		\]
		By Lemma~\ref{lem:FLambdaS}(b), $\{S=\theta\}\in\Fcal^\Lambda_S\subseteq\Fcal^\Lambda_\theta$. By the tower property,
		\[
		\mathbb E\bigl[D\1_{\{S=\theta\}}\,\big|\,\Fcal^\Lambda_S\bigr]
		=\mathbb E\bigl[\1_{\{S=\theta\}}\,\mathbb E[D\,|\,\Fcal^\Lambda_\theta]\,\big|\,\Fcal^\Lambda_S\bigr]=0 .
		\]
		Hence
		\[
		\Ecal^{f,\Lambda}_{S,\theta}[\eta]=\mathbb E[\tilde y_S\,|\,\Fcal^\Lambda_S]=\mathbb E[y_S\,|\,\Fcal^\Lambda_S]=\Ecal^{f,\Lambda}_{S,\tau}[X].
		\]
		
		\emph{(v)} $\llbracket S,\infty\llbracket\in\Lambda_1\subseteq\Lambda_2$, and $\Fcal^{\Lambda_1}_S\subseteq\Fcal^{\Lambda_2}_S$ because every $\Lambda_1$-measurable process is $\Lambda_2$-measurable. The identity is the tower property.
		
		\emph{(vi)} For $\Lambda=\Ocal(\mathbb F)$ we have $\Fcal^\Lambda_S=\Fcal_S$. For $\Lambda=\Pcal(\mathbb F)$, $S$ is a predictable stopping time and $\Fcal^\Lambda_S=\Fcal_{S-}$ \cite[Ch.~IV]{DellacherieMeyer1975}. Since $y-n$ is continuous, $y_S=y_{S-}+\Delta n_S$, and $\mathbb E[\Delta n_S\,|\,\Fcal_{S-}]=0$ for predictable $S$ \cite[Ch.~VI]{DellacherieMeyer1980}.
	\end{proof}
	
	\begin{corollary}[$\Ecal^{f,\Lambda}$-martingale property]\label{cor:Ef-martingale}
		Under the assumptions of Proposition~\ref{prop:LambdaBSDE}, for all $S\le S'\le\tau$ in $\T^\Lambda$,
		\[
		Y_S=\Ecal^{f,\Lambda}_{S,S'}[Y_{S'}].
		\]
	\end{corollary}
	
	\begin{proof}
		Apply Theorem~\ref{thm:Lambda-expectation}(iv) with $\theta=S'$, and use $Y_{S'}=\Ecal^{f,\Lambda}_{S',\tau}[X]$ (Proposition~\ref{prop:LambdaBSDE}(b)).
	\end{proof}
	
	\begin{definition}\label{def:Ef-supermartingale}
		A process $V\in\mathcal D^{2,\Lambda}$ is an \emph{$\Ecal^{f,\Lambda}$-supermartingale} (resp.\ \emph{$\Ecal^{f,\Lambda}$-martingale}) if
		\[
		\Ecal^{f,\Lambda}_{S,S'}[V_{S'}]\le V_S
		\quad(\text{resp.}\ =V_S)
		\qquad\text{for all } S\le S' \text{ in } \T^\Lambda .
		\]
	\end{definition}
	
	\begin{remark}[Why the projection is needed, and why it costs nothing before $\theta$]\label{rem:why-projection}
		\begin{enumerate}[label=(\alph*),leftmargin=*]
			\item \emph{The naive family is not a $\T^\Lambda$-system.} The family $S\mapsto\Ecal^f_{S,\tau}[X]$ is $\Fcal_S$-measurable but in general not $\Fcal^\Lambda_S$-measurable. For instance, if $\Lambda=\Pcal(\mathbb F)$ and $n$ jumps at a predictable time $S$, then $y_S-y_{S-}=\Delta n_S\ne0$, and $y_S$ is not $\Fcal_{S-}$-measurable. Consequently
			\[
			\esssup_{\tau\in\T^\Lambda_S}\Ecal^f_{S,\tau}[\xi_\tau]
			\]
			is not a $\T^\Lambda$-system, and the aggregation theorem \cite[Prop.~2.26]{BankBesslich2019} does not apply to it. With \eqref{eq:def-ELambda}, by contrast, every value is $\Fcal^\Lambda_S$-measurable, and time consistency holds exactly. This is the basis of Section~\ref{sec:Lipschitz}.
			\item \emph{The projection only matters at $\theta$.} Identity \eqref{eq:pre-theta} shows that replacing the intermediate value $y_\theta$ by its $\Fcal^\Lambda_\theta$-projection leaves the solution unchanged on $\llbracket0,\theta\llbracket$, even for a driver that is nonlinear in $(y,z)$. The reason is that the replacement is absorbed by one jump, at time $\theta$, of a martingale strongly orthogonal to $W$; this jump does not affect $z$. The only discrepancy sits on $\{S=\theta\}$, where it is removed by $\mathbb E[\,\cdot\,|\,\Fcal^\Lambda_S]$. The orthogonal component $N$ is therefore not a technical by-product of the general filtration: it is exactly the place where the Meyer information is stored.
			\item \emph{Degenerate case.} If every $\mathbb F$-martingale is continuous (for instance, if $\mathbb F$ is the augmented Brownian filtration), then $\Pcal(\mathbb F)=\Ocal(\mathbb F)$, so $\Lambda$ is forced to equal both, ${}^{\Lambda}N=N$, and $\Ecal^{f,\Lambda}=\Ecal^f$. The theory is genuinely new exactly when $\mathbb F$ carries discontinuous martingales; a typical example is a filtration progressively enlarged by a random time. Meyer fields strictly between the endpoints are given in Example~\ref{ex:Meyer-fields}.
		\end{enumerate}
	\end{remark}
	
	\begin{remark}[Comparison with the endpoint theories]\label{rem:endpoint-comparison}
		For $\Lambda=\Ocal(\mathbb F)$, Theorem~\ref{thm:Lambda-expectation} reduces to the properties of $f$-expectations in a general filtration used by Grigorova et al.\ \cite{Grigorova2017,Grigorova2020} and Baadi--Ouknine \cite{Baadi2017}. For $\Lambda=\Pcal(\mathbb F)$, it identifies the predictable $f$-expectation of Bouhadou--Ouknine \cite{Bouhadou2021} with the left limit $y_{S-}$, and \eqref{eq:LambdaBSDE} becomes their equation, with ${}^{\Pcal}N=N_-$. The $\Lambda$-BSDE \eqref{eq:LambdaBSDE} interpolates between the two through the single term ${}^{\Lambda}N$, and Theorem~\ref{thm:Lambda-expectation}(v) shows that this interpolation is monotone in the information.
	\end{remark}
	
	\section{Itô--Mertens calculus on a Meyer $\sigma$-field and a priori estimates}\label{sec:Ito-Mertens}
	
	The solutions of $\Lambda$-reflected BSDEs are $\Lambda$-measurable and làdlàg. They jump on both sides of a time point, and the jumps have three different origins:
	\begin{itemize}[leftmargin=*]
		\item the predictable reflection $A$;
		\item the right-jump reflection $C$;
		\item the projected orthogonal martingale ${}^{\Lambda}N$, which jumps to the left \emph{and} to the right of a single time (Lemma~\ref{lem:proj-mart}).
	\end{itemize}
	A change-of-variables formula therefore has to keep track of all three. Our approach rests on a simple device, the \emph{optional lift}
	\[
	\widetilde Y:=Y+(N-{}^{\Lambda}N),
	\]
	already met in Remark~\ref{rem:structure-LambdaBSDE}. Its properties are the following:
	\begin{itemize}[leftmargin=*]
		\item $\widetilde Y$ is a strong optional semimartingale in the usual sense, so the Gal'chouk--Lenglart formula applies to it directly;
		\item $\widetilde Y$ has the same left and right limits as $Y$;
		\item $Y={}^{\Lambda}\widetilde Y$, so convex functionals of $Y$ at $\Lambda$-stopping times are dominated by those of $\widetilde Y$.
	\end{itemize}
	The one term that does not reduce to the optional theory is the coupling between the right jumps of the reflection and the discrepancy $N-{}^{\Lambda}N$. It vanishes in $\Fcal^\Lambda_S$-conditional expectation by the characterization of $\Lambda$-projections through $\Lambda$-measurable increasing processes (Lemma~\ref{lem:dual-Lambda}). This is the precise point where the Meyer structure enters the energy estimates.
	
	Throughout, (A$_\Lambda$) is in force.
	
	\subsection{$\Lambda$-Mertens processes and the optional lift}
	
	\begin{definition}[$\Lambda$-Mertens process]\label{def:Lambda-Mertens}
		A $\Lambda$-measurable process $Y$ is a \emph{$\Lambda$-Mertens process with characteristics $(g,Z,N,A,C)$} if, up to indistinguishability on $[0,T]$,
		\begin{equation}\label{eq:Lambda-Mertens}
			Y_t=Y_0-\int_0^tg_r\dd r+\int_0^tZ_r\dd W_r+{}^{\Lambda}\!N_t-A_t-C_{t-},
		\end{equation}
		where:
		\begin{enumerate}[label=\textup{(\roman*)}]
			\item $Y_0\in L^2(\Fcal_0)$, $g$ is progressively measurable with $\mathbb E\int_0^T|g_r|^2\dd r<\infty$, $Z\in\Hcal^2$ and $N\in\Mcal^2_\perp$;
			\item $A=A^1-A^2$, where the $A^i$ are predictable, càdlàg and nondecreasing, with $A^i_0=0$ and $A^i_T\in L^2$;
			\item $C=C^1-C^2$, where the $C^i$ are $\Lambda$-measurable, right-continuous, nondecreasing and purely discontinuous, with $C^i_{0-}=0$, $\Delta C^i_T=0$ and $C^i_T\in L^2$.
		\end{enumerate}
		If $A$ and $C$ are nondecreasing, $Y$ is called a \emph{reflected} $\Lambda$-Mertens process. The \emph{terminal value} of $Y$ is
		\[
		\xi^Y:=Y_T+N_T-{}^{\Lambda}\!N_T .
		\]
	\end{definition}
	
	Every term on the right-hand side of \eqref{eq:Lambda-Mertens} is $\Lambda$-measurable:
	\begin{itemize}[leftmargin=*]
		\item the two integrals are continuous and adapted, hence predictable;
		\item $A$ and $C_-$ are predictable;
		\item ${}^{\Lambda}\!N$ is $\Lambda$-measurable by construction.
	\end{itemize}
	Moreover ${}^{\Lambda}\!N_0=N_0=0$ because $\Fcal^\Lambda_0=\Fcal_0$.
	
	Writing \eqref{eq:Lambda-Mertens} between $t$ and $T$ gives the backward form
	\begin{equation}\label{eq:Lambda-Mertens-backward}
		Y_t=\xi^Y+\int_t^Tg_r\dd r-\int_t^TZ_r\dd W_r-\bigl(N_T-{}^{\Lambda}\!N_t\bigr)+(A_T-A_t)+(C_{T-}-C_{t-}).
	\end{equation}
	This is exactly the structure of the $\Lambda$-RBSDE of Section~\ref{sec:LambdaRBSDE}, with $g_r=f(r,Y_r,Z_r)$. The $\Lambda$-BSDE \eqref{eq:LambdaBSDE} is the case $A=C=0$.
	
	\begin{lemma}[Optional lift]\label{lem:lift}
		Let $Y$ be a $\Lambda$-Mertens process with characteristics $(g,Z,N,A,C)$ and put $\widetilde Y:=Y+N-{}^{\Lambda}\!N$. Then:
		\begin{enumerate}[label=\textup{(\alph*)}]
			\item $\widetilde Y=Y_0+\mathfrak M+\mathfrak A+\mathfrak B$, with
			\[
			\mathfrak M:=\int_0^\cdot Z\dd W+N,\qquad
			\mathfrak A:=-\int_0^\cdot g\dd r-A,\qquad
			\mathfrak B:=-C_- .
			\]
			Here $\mathfrak M$ is a square-integrable càdlàg martingale with $[\mathfrak M]=\int_0^\cdot|Z_r|^2\dd r+[N]$, $\mathfrak A$ is càdlàg, adapted and of finite variation, and $\mathfrak B$ is left-continuous, predictable, purely discontinuous and of finite variation, with $\mathfrak B_0=0$. Thus $\widetilde Y$ is a strong optional semimartingale in the sense of Gal'chouk and Lenglart \cite{Galchouk1981,Lenglart1980}, and $\widetilde Y_T=\xi^Y$.
			\item $\widetilde Y_-=Y_-$ on $(0,T]$, $\widetilde Y_+=Y_+$ on $[0,T)$, and ${}^{\Lambda}\widetilde Y=Y$. Moreover, a.s., $\widetilde Y_r=Y_r$ for all but countably many $r$.
			\item The jumps are
			\[
			\Delta\widetilde Y=\Delta N-\Delta A,\qquad \widetilde Y_+-\widetilde Y=-\Delta C,
			\]
			\[
			\Delta Y=({}^{\Lambda}\!N-N_-)-\Delta A,\qquad Y_+-Y=(N-{}^{\Lambda}\!N)-\Delta C\quad\text{on }[0,T).
			\]
			\item For every $S\in\T^\Lambda$ and every convex $\Phi:\mathbb R\to\mathbb R$ with $\Phi(\widetilde Y_S)\in L^1$,
			\[
			\Phi(Y_S)\le\mathbb E[\Phi(\widetilde Y_S)\,|\,\Fcal^\Lambda_S].
			\]
			\item With $\mathrm{Var}$ denoting total variation on $[0,T]$,
			\begin{multline*}
				\mathbb E\bigl[\sup_t|Y_t|^2\bigr]\le4\,\mathbb E\bigl[\sup_t|\widetilde Y_t|^2\bigr]\\
				\le20\,\mathbb E\Bigl[|Y_0|^2+T\!\int_0^T\!|g_r|^2\dd r+4\!\int_0^T\!|Z_r|^2\dd r+4[N]_T+\mathrm{Var}(A)_T^2+\mathrm{Var}(C)_T^2\Bigr].
			\end{multline*}
		\end{enumerate}
	\end{lemma}
	
	\begin{proof}
		(a) Subtract ${}^{\Lambda}\!N$ and add $N$ in \eqref{eq:Lambda-Mertens}. Since $[W^i,N]=0$, we get $[\mathfrak M]=\int|Z|^2\dd r+[N]$. The process $C_-$ is left-continuous and adapted, hence predictable, and it is of finite variation and purely discontinuous because $C$ is. Finally,
		\[
		\widetilde Y_T=Y_T+N_T-{}^{\Lambda}\!N_T=\xi^Y .
		\]
		
		(b) The first two identities and the countability statement follow from Lemma~\ref{lem:proj-mart}(b)--(c) applied to $N$. Since $Y$ is $\Lambda$-measurable and ${}^{\Lambda}(N-{}^{\Lambda}N)=0$, we get ${}^{\Lambda}\widetilde Y=Y$.
		
		(c) This is read off from (a) and Lemma~\ref{lem:proj-mart}(b).
		
		(d) By (b), $Y_S=\mathbb E[\widetilde Y_S\,|\,\Fcal^\Lambda_S]$. Apply the conditional Jensen inequality.
		
		(e) The first inequality is Lemma~\ref{lem:Doob-Lambda} applied to $\widetilde Y$, since $Y={}^{\Lambda}\widetilde Y$. For the second, from (a),
		\[
		\sup_t|\widetilde Y_t|\le|Y_0|+\int_0^T|g_r|\dd r+\sup_t|\mathfrak M_t|+\mathrm{Var}(A)_T+\mathrm{Var}(C)_T .
		\]
		Use $(a_1+\dots+a_5)^2\le5\sum a_i^2$, the Cauchy--Schwarz inequality for the $\dd r$-integral, and Doob's inequality $\mathbb E[\sup|\mathfrak M|^2]\le4\,\mathbb E[\mathfrak M]_T$.
	\end{proof}
	
	\begin{remark}
		One could instead regard $Y$ itself as an optional semimartingale with respect to the \emph{unusual} filtration $(\Fcal^\Lambda_t)_t$, which is not right-continuous, and invoke Gal'chouk's calculus for such filtrations \cite{Galchouk1981}. The lift avoids this. It works in the usual filtration $\mathbb F$, where $N$ is an ordinary càdlàg martingale and the classical Gal'chouk--Lenglart formula is available, and it returns to $Y$ through the single identity $Y={}^{\Lambda}\widetilde Y$.
	\end{remark}
	
	\subsection{The Itô--Mertens formula}
	
	\begin{theorem}[Itô--Mertens formula for $\Lambda$-Mertens processes]\label{thm:Ito-Mertens}
		Let $Y$ be a $\Lambda$-Mertens process with characteristics $(g,Z,N,A,C)$, let $\widetilde Y$ be its optional lift, and let $F\in C^{1,2}([0,T]\times\mathbb R)$. Then, a.s., for all $\mathbb F$-stopping times $\sigma\le\rho\le T$,
		\begin{equation}\label{eq:Ito-Mertens}
			\begin{aligned}
				F(\rho,\widetilde Y_\rho)={}&F(\sigma,\widetilde Y_\sigma)
				+\int_\sigma^\rho\bigl(\partial_tF(r,Y_r)-\partial_xF(r,Y_r)\,g_r+\tfrac12\partial_{xx}F(r,Y_r)|Z_r|^2\bigr)\dd r\\
				&-\int_{]\sigma,\rho]}\partial_xF(r,Y_{r-})\dd A_r
				+\int_{]\sigma,\rho]}\partial_xF(r,Y_{r-})\bigl(Z_r\dd W_r+\dd N_r\bigr)
				+\frac12\int_{]\sigma,\rho]}\partial_{xx}F(r,Y_{r-})\dd\langle N^c\rangle_r\\
				&+\sum_{\sigma<r\le\rho}\Bigl[F(r,\widetilde Y_r)-F(r,Y_{r-})-\partial_xF(r,Y_{r-})(\Delta N_r-\Delta A_r)\Bigr]\\
				&+\sum_{\sigma\le r<\rho}\Bigl[F(r,Y_{r+})-F(r,\widetilde Y_r)\Bigr].
			\end{aligned}
		\end{equation}
		Here $\widetilde Y_r=Y_r+N_r-{}^{\Lambda}\!N_r$ and $Y_{r+}=\widetilde Y_r-\Delta C_r$. Both series converge absolutely a.s.
	\end{theorem}
	
	\begin{proof}
		By Lemma~\ref{lem:lift}(a), $\widetilde Y$ is a strong optional semimartingale with decomposition $Y_0+\mathfrak M+\mathfrak A+\mathfrak B$. Theorem~\ref{thm:GL} with $k=1$ gives
		\[
		\begin{aligned}
			F(\rho,\widetilde Y_\rho)={}&F(\sigma,\widetilde Y_\sigma)+\int_\sigma^\rho\partial_tF(r,\widetilde Y_r)\dd r
			+\int_{]\sigma,\rho]}\partial_xF(r,\widetilde Y_{r-})\dd(\mathfrak A+\mathfrak M)_r
			+\tfrac12\int_{]\sigma,\rho]}\partial_{xx}F(r,\widetilde Y_{r-})\dd\langle\mathfrak M^c\rangle_r\\
			&+\sum_{\sigma<r\le\rho}\bigl[F(r,\widetilde Y_r)-F(r,\widetilde Y_{r-})-\partial_xF(r,\widetilde Y_{r-})\Delta\widetilde Y_r\bigr]\\
			&+\int_{[\sigma,\rho[}\partial_xF(r,\widetilde Y_r)\dd\mathfrak B_{r+}
			+\sum_{\sigma\le r<\rho}\bigl[F(r,\widetilde Y_{r+})-F(r,\widetilde Y_r)-\partial_xF(r,\widetilde Y_r)(\widetilde Y_{r+}-\widetilde Y_r)\bigr].
		\end{aligned}
		\]
		We now substitute the identities of Lemma~\ref{lem:lift}:
		\begin{itemize}[leftmargin=*]
			\item $\widetilde Y_-=Y_-$ and $\widetilde Y_+=Y_+$;
			\item $\widetilde Y_r=Y_r$ and $\widetilde Y_{r-}=Y_r$ for all but countably many $r$, which is irrelevant for $\dd r$-integrals;
			\item $\langle\mathfrak M^c\rangle=\int|Z|^2\dd r+\langle N^c\rangle$, since $\langle W^i,N^c\rangle=\langle W^i,N\rangle=0$;
			\item $\Delta\widetilde Y=\Delta N-\Delta A$;
			\item $\mathfrak B$ is purely discontinuous with $\mathfrak B_{r+}-\mathfrak B_r=-\Delta C_r$, so that
			\[
			\int_{[\sigma,\rho[}\partial_xF(r,\widetilde Y_r)\dd\mathfrak B_{r+}=-\sum_{\sigma\le r<\rho}\partial_xF(r,\widetilde Y_r)\Delta C_r,
			\]
			while $\widetilde Y_{r+}-\widetilde Y_r=-\Delta C_r$.
		\end{itemize}
		The two terms in $\partial_xF(r,\widetilde Y_r)\Delta C_r$ cancel, which leaves the last sum in \eqref{eq:Ito-Mertens}. That sum converges absolutely, because $|F(r,\widetilde Y_r-\Delta C_r)-F(r,\widetilde Y_r)|\le\sup|\partial_xF|\,|\Delta C_r|$, where the supremum is over the compact set $[0,T]\times[-\sup|\widetilde Y|,\sup|\widetilde Y|]$, and $\sum|\Delta C_r|\le\mathrm{Var}(C)_T$. Absolute convergence of the left-jump series is part of the Gal'chouk--Lenglart theorem.
	\end{proof}
	
	\begin{corollary}[Energy identity]\label{cor:energy}
		In the setting of Theorem~\ref{thm:Ito-Mertens}, let $\beta\ge0$. Then, a.s., for all $\mathbb F$-stopping times $\sigma\le\rho\le T$,
		\begin{equation}\label{eq:energy}
			\begin{aligned}
				&e^{\beta\sigma}\widetilde Y_\sigma^2+\int_\sigma^\rho e^{\beta r}\bigl(\beta Y_r^2+|Z_r|^2\bigr)\dd r+\int_{]\sigma,\rho]}e^{\beta r}\dd[N]_r
				+\sum_{\sigma<r\le\rho}e^{\beta r}(\Delta A_r)^2+\sum_{\sigma\le r<\rho}e^{\beta r}(\Delta C_r)^2\\
				&=e^{\beta\rho}\widetilde Y_\rho^2+2\int_\sigma^\rho e^{\beta r}Y_rg_r\dd r
				+2\int_{]\sigma,\rho]}e^{\beta r}Y_{r-}\dd A_r
				+2\sum_{\sigma\le r<\rho}e^{\beta r}Y_r\,\Delta C_r\\
				&\quad+2\sum_{\sigma\le r<\rho}e^{\beta r}\bigl(N_r-{}^{\Lambda}\!N_r\bigr)\Delta C_r
				-2\int_{]\sigma,\rho]}e^{\beta r}Y_{r-}\bigl(Z_r\dd W_r+\dd N_r\bigr)
				+2\int_{]\sigma,\rho]}e^{\beta r}\Delta A_r\dd N_r .
			\end{aligned}
		\end{equation}
	\end{corollary}
	
	\begin{proof}
		Apply \eqref{eq:Ito-Mertens} with $F(t,x)=e^{\beta t}x^2$.
		
		\emph{Left jumps.} The bracket in the first sum equals $e^{\beta r}(\Delta N_r-\Delta A_r)^2$. Together with the term in $\langle N^c\rangle$,
		\[
		\int e^{\beta r}\dd\langle N^c\rangle_r+\sum e^{\beta r}(\Delta N_r-\Delta A_r)^2
		=\int e^{\beta r}\dd[N]_r+\sum e^{\beta r}(\Delta A_r)^2-2\sum e^{\beta r}\Delta A_r\Delta N_r .
		\]
		The last sum equals $\int e^{\beta r}\Delta A_r\dd N_r$, because $\Delta A$ is predictable and carried by a countable union of graphs of predictable times.
		
		\emph{Right jumps.} The bracket in the second sum equals
		\[
		e^{\beta r}\bigl[(\widetilde Y_r-\Delta C_r)^2-\widetilde Y_r^2\bigr]=e^{\beta r}(\Delta C_r)^2-2e^{\beta r}\widetilde Y_r\Delta C_r .
		\]
		The term $-2\sum e^{\beta r}\widetilde Y_r\Delta C_r$, once moved to the other side, splits according to $\widetilde Y_r=Y_r+(N_r-{}^{\Lambda}\!N_r)$.
		
		\emph{Rearrangement.} Collecting terms and moving the nonnegative quantities to the left-hand side gives \eqref{eq:energy}.
	\end{proof}
	
	\subsection{A priori estimates}
	
	For two $\Lambda$-Mertens processes $Y^1$ and $Y^2$ with characteristics $(g^i,Z^i,N^i,A^i,C^i)$, the difference $\delta Y:=Y^1-Y^2$ is again a $\Lambda$-Mertens process. Its characteristics are
	\[
	(\delta g,\delta Z,\delta N,\delta A,\delta C):=(g^1-g^2,\ Z^1-Z^2,\ N^1-N^2,\ A^1-A^2,\ C^1-C^2),
	\]
	and its terminal value is $\delta\xi:=\xi^{Y^1}-\xi^{Y^2}$. We shall use the following sign condition on the reflection terms.
	
	\smallskip
	\noindent\textbf{(K)} A.s., the signed measures
	\[
	\delta Y_{r-}\dd(\delta A)_r\ \text{on }]0,T]
	\qquad\text{and}\qquad
	\sum_{r}\delta Y_r\,\Delta(\delta C)_r\,\varepsilon_r\ \text{on }[0,T[
	\]
	are nonpositive, where $\varepsilon_r$ denotes the Dirac mass at $r$.
	
	\begin{lemma}[Skorokhod conditions imply (K)]\label{lem:K}
		Let $\xi$ be a $\Lambda$-measurable obstacle, with envelopes $\xi^{\leftarrow}$, $\xi^{\rightarrow}$ and $\bar\xi$ as in \eqref{eq:envelopes}. For $i=1,2$, let $Y^i$ be a reflected $\Lambda$-Mertens process satisfying the following three conditions:
		\begin{enumerate}[label=\textup{(SK\arabic*)}]
			\item $Y^i_S\ge\xi_S$ for all $S\in\T^\Lambda$;
			\item $\int_0^T\1_{\{Y^i_r>\bar\xi_r\}}\dd A^{i,c}_r=0$, and $(Y^i_{\tau-}-\xi^{\leftarrow}_\tau)\Delta A^i_\tau=0$ for every predictable stopping time $\tau$;
			\item $(Y^i_S-\xi_S)\Delta C^i_S=0$ for every $S\in\T^\Lambda$.
		\end{enumerate}
		Then (K) holds for $\delta Y=Y^1-Y^2$.
	\end{lemma}
	
	\begin{proof}
		\emph{Step 1: the conditions hold pathwise.} By Lemma~\ref{lem:esssup-sup}, (SK1) gives $Y^i\ge\xi$ up to evanescence. Hence, for all $r$,
		\[
		Y^i_{r-}\ge\xi^{\leftarrow}_r\quad\text{and}\quad Y^i_{r+}\ge\xi^{\rightarrow}_r,
		\]
		so $Y^i_r\ge\bar\xi_r$ at every continuity point $r$ of $Y^i$, that is, for all but countably many $r$. The process $(Y^i-\xi)\Delta C^i$ is $\Lambda$-measurable, so (SK3) and Lemma~\ref{lem:esssup-sup} show that it vanishes up to evanescence. The process $(Y^i_--\xi^{\leftarrow})\Delta A^i$ is predictable; note that $\xi^{\leftarrow}$ is predictable by \cite[Rem.~2.27]{BankBesslich2019} and Lemma~\ref{lem:FLambdaS}(a). By the predictable section theorem, (SK2) shows that it also vanishes up to evanescence.
		
		\emph{Step 2: the reflection of $Y^1$.} The continuous measure $\dd A^{1,c}$ does not charge the countable set of discontinuities of $Y^1$ and $Y^2$. Hence, by (SK2) and Step~1,
		\[
		\delta Y_{r-}\dd A^{1,c}_r=(Y^1_r-Y^2_r)\dd A^{1,c}_r=(\bar\xi_r-Y^2_r)\dd A^{1,c}_r\le0 .
		\]
		For the jumps,
		\[
		\delta Y_{r-}\Delta A^1_r=(\xi^{\leftarrow}_r-Y^2_{r-})\Delta A^1_r\le0,
		\qquad
		\delta Y_r\Delta C^1_r=(\xi_r-Y^2_r)\Delta C^1_r\le0 .
		\]
		
		\emph{Step 3: the reflection of $Y^2$.} Exchanging the roles of $Y^1$ and $Y^2$ gives $-\delta Y_{r-}\dd A^2_r\le0$ and $-\delta Y_r\Delta C^2_r\le0$.
		
		Adding Steps 2 and 3 gives (K).
	\end{proof}
	
	\begin{proposition}[A priori estimate]\label{prop:apriori}
		Let $Y^1$ and $Y^2$ be $\Lambda$-Mertens processes such that $\delta Y$ satisfies (K). Then, for every $\beta>0$ and $S\in\T^\Lambda$,
		\begin{multline}\label{eq:apriori-cond}
			e^{\beta S}|\delta Y_S|^2+\mathbb E\Bigl[\int_S^Te^{\beta r}\bigl(\tfrac\beta2|\delta Y_r|^2+|\delta Z_r|^2\bigr)\dd r+\int_{]S,T]}e^{\beta r}\dd[\delta N]_r\ \Big|\ \Fcal^\Lambda_S\Bigr]\\
			\le\mathbb E\Bigl[e^{\beta T}|\delta\xi|^2+\frac2\beta\int_S^Te^{\beta r}|\delta g_r|^2\dd r\ \Big|\ \Fcal^\Lambda_S\Bigr].
		\end{multline}
		In particular, with $S=0$,
		\begin{equation}\label{eq:apriori-L2}
			\mathbb E\int_0^Te^{\beta r}\bigl(\tfrac\beta2|\delta Y_r|^2+|\delta Z_r|^2\bigr)\dd r+\mathbb E\int_{]0,T]}e^{\beta r}\dd[\delta N]_r
			\le\mathbb E\bigl[e^{\beta T}|\delta\xi|^2\bigr]+\frac2\beta\,\mathbb E\int_0^Te^{\beta r}|\delta g_r|^2\dd r .
		\end{equation}
	\end{proposition}
	
	\begin{proof}
		Apply \eqref{eq:energy} to $\delta Y$ with $\sigma=S$ and $\rho=T$, recalling that $\delta\widetilde Y_T=\delta\xi$. Fix $G\in\Fcal^\Lambda_S$, multiply by $\1_G$ and take expectations. We treat the terms on the right-hand side of \eqref{eq:energy} one by one.
		
		\emph{(1) Stochastic integrals.} By Lemma~\ref{lem:lift}(e), $\mathbb E[\sup_t|\delta Y_t|^2]<\infty$. By the Burkholder--Davis--Gundy and Cauchy--Schwarz inequalities, $\int e^{\beta r}\delta Y_{r-}(\delta Z\dd W+\dd\delta N)$ and $\int e^{\beta r}\Delta\delta A_r\dd\delta N_r$ are uniformly integrable martingales. Indeed, the latter has square-bracket bounded by $\mathrm{Var}(\delta A)_T^2[\delta N]_T$ up to the factor $e^{2\beta T}$. Since $G\in\Fcal_S$, their contributions vanish.
		
		\emph{(2) The coupling term.} The term $2\sum_{S\le r<T}e^{\beta r}(\delta N_r-{}^{\Lambda}\delta N_r)\Delta\delta C_r$ equals
		\[
		2\int_{[S,T[}H_r\dd C^1_r-2\int_{[S,T[}H_r\dd C^2_r,
		\qquad
		H:=e^{\beta\cdot}(\delta N-{}^{\Lambda}\delta N).
		\]
		We have ${}^{\Lambda}H=0$, since $e^{\beta\cdot}$ is deterministic, and $\mathbb E[\sup|H|^2]<\infty$ by Lemma~\ref{lem:Doob-Lambda}. By Lemma~\ref{lem:dual-Lambda}, its contribution vanishes.
		
		\emph{(3) Reflection terms.} By (K), $2\int e^{\beta r}\delta Y_{r-}\dd\delta A_r+2\sum e^{\beta r}\delta Y_r\Delta\delta C_r\le0$.
		
		\emph{(4) Driver term.} By Young's inequality, $2\delta Y_r\delta g_r\le\frac\beta2|\delta Y_r|^2+\frac2\beta|\delta g_r|^2$.
		
		\emph{(5) Left-hand side.} The jump terms in $(\Delta\delta A)^2$ and $(\Delta\delta C)^2$ are nonnegative and may be dropped. By Lemma~\ref{lem:lift}(d) with $\Phi(x)=x^2$, and since $e^{\beta S}$ and $\1_G$ are $\Fcal^\Lambda_S$-measurable,
		\[
		\mathbb E\bigl[\1_Ge^{\beta S}|\delta Y_S|^2\bigr]\le\mathbb E\bigl[\1_Ge^{\beta S}|\delta\widetilde Y_S|^2\bigr].
		\]
		
		Combining (1)--(5) gives \eqref{eq:apriori-cond} integrated against $\1_G$ for every $G\in\Fcal^\Lambda_S$, which is the conditional statement.
	\end{proof}
	
	\begin{corollary}[Uniqueness of the characteristics]\label{cor:uniq-characteristics}
		Let $Y^1$ and $Y^2$ be $\Lambda$-Mertens processes with $g^1=g^2$ and $\xi^{Y^1}=\xi^{Y^2}$, and assume that $\delta Y$ satisfies (K). Then $Y^1=Y^2$ up to evanescence, $Z^1=Z^2$ $\dd\mathbb P\otimes\dd r$-a.e., $N^1=N^2$, $A^1=A^2$ and $C^1=C^2$.
	\end{corollary}
	
	\begin{proof}
		By \eqref{eq:apriori-cond}, $\delta Y_S=0$ for all $S\in\T^\Lambda$, so $\delta Y=0$ up to evanescence by Lemma~\ref{lem:esssup-sup}. Also $\delta Z=0$ and $[\delta N]_T=0$, hence $\delta N=0$.
		
		Then \eqref{eq:Lambda-Mertens} reduces to $\delta A=-\delta C_-$. The left-hand side is right-continuous and the right-hand side is left-continuous, so $\delta A$ and $\delta C_-$ are continuous. Since $\delta C$ is purely discontinuous and $(\delta C_-)_{r+}=\delta C_r$, continuity of $\delta C_-$ forces $\Delta\delta C\equiv0$, hence $\delta C=0$ and $\delta A=0$.
	\end{proof}
	
	\begin{remark}[Use in the sequel]\label{rem:use-apriori}
		\begin{enumerate}[label=(\alph*),leftmargin=*]
			\item Together with Lemma~\ref{lem:K}, Corollary~\ref{cor:uniq-characteristics} gives uniqueness of the $\Lambda$-RBSDE with a frozen driver (Section~\ref{sec:LambdaRBSDE}).
			\item Estimate \eqref{eq:apriori-L2} with $g^i_r=f(r,U^i_r,V^i_r)$ gives
			\[
			\frac2\beta\,\mathbb E\int e^{\beta r}|\delta g_r|^2\dd r\le\frac{4L^2}\beta\,\mathbb E\int e^{\beta r}\bigl(|\delta U_r|^2+|\delta V_r|^2\bigr)\dd r .
			\]
			This is the contraction used for Lipschitz drivers in Section~\ref{sec:Lipschitz}. For $\beta\ge\max(2,8L^2)$, the Picard map is a strict contraction, with constant $\frac12$ for the squared norm, on $\Hcal^2_\beta(\Lambda)\times\Hcal^2_\beta$, where these spaces carry the norm $\mathbb E\int e^{\beta r}(|Y_r|^2+|Z_r|^2)\dd r$.
			\item The maximal bound $\mathbb E[\sup_t|\delta Y_t|^2]$ cannot be obtained from \eqref{eq:energy} by the usual Burkholder--Davis--Gundy argument. The coupling term $\sum(\delta N-{}^{\Lambda}\delta N)\Delta\delta C$ vanishes only in conditional expectation and is not pathwise small. Instead, one combines the $\Lambda$-Snell representation with Lemma~\ref{lem:Doob-Lambda}; see Theorem~\ref{thm:frozen}(c). This is the only point where the Meyer setting forces a genuinely different route from the optional theory \cite{Grigorova2017}.
		\end{enumerate}
	\end{remark}
	
	\section{The linear $\Lambda$-Snell envelope and its Mertens decomposition}\label{sec:linear-Snell}
	
	This section supplies the linear building block of the reflected theory. The aggregation and decomposition of $\Lambda$-supermartingales are due to El Karoui \cite{ElKaroui1981}, and the presentation we use is that of Bank and Besslich \cite{BankBesslich2019}. Three points have to be added before these results can serve as the reflection part of a backward equation:
	\begin{enumerate}[label=(\roman*)]
		\item \emph{square integrability} of the reflection processes $A$ and $C$ (Lemma~\ref{lem:GarsiaNeveu});
		\item the \emph{martingale representation} of the $\Lambda$-martingale part through $(Z,{}^{\Lambda}N)$ (Theorem~\ref{thm:Snell-Mertens}(a));
		\item a \emph{Skorokhod condition for the continuous part} $A^c$, which is not contained in \cite{ElKaroui1981,BankBesslich2019} (Lemma~\ref{lem:Ac}).
	\end{enumerate}
	No recollement or aggregation hypothesis is needed. Throughout, (A$_\Lambda$) is in force.
	
	\begin{remark}[Horizon]\label{rem:horizon}
		The results of \cite{ElKaroui1981,BankBesslich2019} are formulated on $[0,\infty]$. We apply them after the standard extension
		\[
		\Fcal_t:=\Fcal_T\ \text{ and }\ \xi_t:=\xi_T\quad\text{for } t>T,
		\]
		with $\Lambda$ extended by $\Fcal^\Lambda_T\otimes\mathcal B((T,\infty))$. Since $\xi_T$ is $\Fcal^\Lambda_T$-measurable, the Snell envelope below satisfies $U_t=\xi_T$ for $t\ge T$. In particular $U_{T+}=U_T=\xi_T$, so the right-jump process satisfies $\Delta C_T=U_T-{}^{\Lambda}(U_+)_T=0$, and all reflection processes are constant after $T$.
	\end{remark}
	
	\subsection{Snell envelope}
	
	\begin{theorem}[$\Lambda$-Snell envelope]\label{thm:Lambda-Snell}
		Let $\xi$ be an obstacle. For $S\in\T^\Lambda$, let $\T^\Lambda_S:=\{\tau\in\T^\Lambda:\tau\ge S\}$ and
		\[
		U(S):=\esssup_{\tau\in\T^\Lambda_S}\mathbb E[\xi_\tau\,|\,\Fcal^\Lambda_S].
		\]
		\begin{enumerate}[label=\textup{(\alph*)}]
			\item There is a $\Lambda$-supermartingale $U$ of class $(D^\Lambda)$, unique up to indistinguishability, with $U_S=U(S)$ for every $S\in\T^\Lambda$. It is the smallest $\Lambda$-supermartingale dominating $\xi$.
			\item $|U|\le L^\xi$ up to evanescence, hence $\mathbb E[\sup_t|U_t|^2]\le4\,\mathbb E[(\xi^*)^2]$.
			\item $U$ admits the unique decomposition
			\[
			U=M-A-C_-,
			\]
			where:
			\begin{itemize}[leftmargin=*]
				\item $M$ is a $\Lambda$-martingale;
				\item $A$ is predictable, càdlàg and nondecreasing with $A_0=0$;
				\item $C$ is $\Lambda$-measurable, right-continuous, nondecreasing and purely discontinuous, with $C_{0-}=0$ and $\Delta C_T=0$.
			\end{itemize}
			Moreover,
			\[
			\Delta A=U_--{}^{\Pcal}U,\qquad
			\Delta C=U-{}^{\Lambda}(U_+),
			\]
			\[
			U={}^{\Lambda}(U_+)\vee\xi,\qquad
			U_-={}^{\Pcal}U\vee\xi^{\leftarrow},
			\]
			and, up to evanescence,
			\[
			\{\Delta A>0\}\subseteq\{U_-=\xi^{\leftarrow}\},\qquad\{\Delta C>0\}\subseteq\{U=\xi\}.
			\]
		\end{enumerate}
	\end{theorem}
	
	\begin{proof}
		\emph{Positivity shift.} The results of \cite{BankBesslich2019} are stated for nonnegative systems, so we shift. Put $\hat\xi:=\xi+L^\xi\ge0$. Since $L^\xi$ is a $\Lambda$-martingale, for $\tau\ge S$ we have $\mathbb E[L^\xi_\tau\,|\,\Fcal^\Lambda_S]=L^\xi_S$, hence
		\[
		\esssup_{\tau\in\T^\Lambda_S}\mathbb E[\hat\xi_\tau\,|\,\Fcal^\Lambda_S]=U(S)+L^\xi_S .
		\]
		The system $(\hat\xi_S)_{S\in\T^\Lambda}$ is nonnegative, of class $(D^\Lambda)$ (it is dominated by $2L^\xi$), and aggregated by the $\Lambda$-measurable process $\hat\xi$.
		
		\emph{(a)} By \cite[Th.~2.29, Prop.~2.31]{BankBesslich2019}, its Snell envelope $\hat U$ is a $\Lambda$-supermartingale of class $(D^\Lambda)$ aggregating $U(\cdot)+L^\xi$. Then $U:=\hat U-L^\xi$ aggregates $U(\cdot)$. Minimality transfers through the shift, because adding a $\Lambda$-martingale preserves the $\Lambda$-supermartingale property. Uniqueness follows from Lemma~\ref{lem:esssup-sup}.
		
		\emph{(b)} For $\tau\ge S$, $|\mathbb E[\xi_\tau\,|\,\Fcal^\Lambda_S]|\le\mathbb E[\xi^*\,|\,\Fcal^\Lambda_S]=L^\xi_S$. Hence $|U_S|\le L^\xi_S$, and Lemmas~\ref{lem:esssup-sup} and~\ref{lem:Doob-Lambda} give the rest.
		
		\emph{(c) Decomposition.} By \cite[Prop.~2.26(ii), 2.31]{BankBesslich2019}, $\hat U=\hat M-A-C_-$ with $\hat M$ a $\Lambda$-martingale and $(A,C)$ as stated; $\Delta C_T=0$ by Remark~\ref{rem:horizon}. Put $M:=\hat M-L^\xi$. By Lemma~\ref{lem:proj-mart}, the $\Lambda$-martingale $L^\xi$ satisfies
		\[
		L^\xi_-={}^{\Pcal}L^\xi\quad\text{and}\quad{}^{\Lambda}(L^\xi_+)=L^\xi .
		\]
		Indeed, $L^\xi_-=\mathfrak m_-$, ${}^{\Pcal}L^\xi={}^{\Pcal}\mathfrak m=\mathfrak m_-$ and $L^\xi_+=\mathfrak m$ for $\mathfrak m:=\mathbb E[\xi^*\,|\,\Fcal_\cdot]$. Hence \cite[Prop.~2.28(ii)]{BankBesslich2019} applied to $\hat U$ gives the jump formulas for $U$, since the shift cancels.
		
		\emph{(c) Snell identities and supports.} By \cite[Prop.~2.33]{BankBesslich2019},
		\[
		\hat U={}^{\Lambda}(\hat U_+)\vee\hat\xi,\qquad\hat U_-={}^{\Pcal}\hat U\vee{}^{*}\hat\xi,
		\]
		\[
		\{\Delta A>0\}\subseteq\{\hat U_-={}^{*}\hat\xi\},\qquad\{\Delta C>0\}\subseteq\{\hat U=\hat\xi\}.
		\]
		Since $L^\xi$ has left limits, ${}^{*}\hat\xi=\xi^{\leftarrow}+L^\xi_-$. Subtracting $L^\xi$, respectively $L^\xi_-$, gives the stated identities and inclusions.
	\end{proof}
	
	\subsection{Square integrability of the reflection}
	
	\begin{lemma}[A Garsia--Neveu bound]\label{lem:GarsiaNeveu}
		In the setting of Theorem~\ref{thm:Lambda-Snell},
		\[
		\mathbb E\bigl[(A_T+C_T)^2\bigr]\le144\,\mathbb E[(\xi^*)^2].
		\]
	\end{lemma}
	
	\begin{proof}
		\emph{Setting.} Put $K:=A+C_-$. It is nondecreasing, $K_0=0$, $K_T=A_T+C_T$ (because $\Delta C_T=0$), and $K_t$ is $\Fcal_{t-}\subseteq\Fcal^\Lambda_t$-measurable. Since $M=U+K$ is a $\Lambda$-martingale with $M_T=U_T+K_T$, for every deterministic $t$
		\[
		\mathbb E[K_T-K_t\,|\,\Fcal^\Lambda_t]=U_t-\mathbb E[U_T\,|\,\Fcal^\Lambda_t]\le2L^\xi_t=\mathbb E[\zeta\,|\,\Fcal^\Lambda_t],
		\qquad\zeta:=2\xi^* .
		\]
		
		\emph{Step 1: a discrete bound.} Fix $n$, set $t_k:=kT2^{-n}$, $\mathcal G_k:=\Fcal^\Lambda_{t_k}$, $c>0$, $D_k:=K_{t_k}\wedge c$ and $\Delta D_k:=D_k-D_{k-1}$, with $D_{-1}:=0$. The map $x\mapsto x\wedge c$ is nondecreasing and $1$-Lipschitz, so
		\[
		D_{2^n}-D_k\le K_T-K_{t_k}.
		\]
		Using the telescoping identity $D_{2^n}^2=\sum_k\Delta D_k\bigl(2(D_{2^n}-D_k)+\Delta D_k\bigr)$ and the $\mathcal G_k$-measurability of $\Delta D_k\ge0$,
		\[
		\mathbb E[D_{2^n}^2]
		\le2\sum_k\mathbb E\bigl[\Delta D_k\,\mathbb E[\zeta\,|\,\mathcal G_k]\bigr]+\mathbb E\Bigl[D_{2^n}\max_k\Delta D_k\Bigr]
		\le2\,\mathbb E[D_{2^n}\zeta]+\mathbb E\bigl[D_{2^n}(J_n\wedge c)\bigr],
		\]
		where $J_n:=\max_k(K_{t_k}-K_{t_{k-1}})$. Note that $D_{2^n}=K_T\wedge c$ does not depend on $n$.
		
		\emph{Step 2: passage to the limit $n\to\infty$.} Since $K$ is nondecreasing on the compact interval $[0,T]$,
		\[
		\limsup_n J_n\le J:=\sup_r(K_{r+}-K_{r-})=\sup_r(\Delta A_r+\Delta C_r).
		\]
		Since $D_{2^n}(J_n\wedge c)\le c^2$, reverse Fatou gives
		\[
		\mathbb E[(K_T\wedge c)^2]\le2\,\mathbb E[(K_T\wedge c)\zeta]+\mathbb E[(K_T\wedge c)J].
		\]
		By Cauchy--Schwarz, $\|K_T\wedge c\|_2\le2\|\zeta\|_2+\|J\|_2$, and $c\uparrow\infty$ gives $\|K_T\|_2\le2\|\zeta\|_2+\|J\|_2$.
		
		\emph{Step 3: bound on $J$.} By Theorem~\ref{thm:Lambda-Snell}(c) and $|U|\le L^\xi$,
		\[
		\Delta A_r\le|U_{r-}|+|{}^{\Pcal}U_r|\le2\mathfrak m_{r-},
		\qquad
		\Delta C_r\le|U_r|+|{}^{\Lambda}(U_+)_r|\le2L^\xi_r .
		\]
		Hence $J\le2\sup\mathfrak m+2\sup L^\xi$. By Doob's inequality and Lemma~\ref{lem:Doob-Lambda}, $\|J\|_2\le8\|\xi^*\|_2$.
		
		\emph{Conclusion.} $\|K_T\|_2\le4\|\xi^*\|_2+8\|\xi^*\|_2=12\|\xi^*\|_2$.
	\end{proof}
	
	\subsection{Skorokhod condition for the continuous part}
	
	\begin{lemma}\label{lem:Ac}
		In the setting of Theorem~\ref{thm:Lambda-Snell}, let $A=A^c+A^d$ be the decomposition into continuous and purely discontinuous parts. Then
		\[
		\int_0^T\1_{\{U_r>\bar\xi_r\}}\dd A^c_r=0\quad\text{a.s.}
		\]
		Since $U_r\ge\bar\xi_r$ at all continuity points of $U$, this means that $U_r=\bar\xi_r$ for $\dd A^c$-a.e.\ $r$.
	\end{lemma}
	
	\begin{proof}
		\emph{Setting.} Use the shifted quantities $\hat U=U+L^\xi$ and $\hat\xi=\xi+L^\xi\ge0$ from the proof of Theorem~\ref{thm:Lambda-Snell}. For $\lambda\in(0,1)$ and $S\in\T^\Lambda$, let
		\[
		T^\lambda_S:=\inf\{t\ge S:\ \lambda\hat U_t\le\hat\xi_t\}.
		\]
		The system $(\hat\xi_S)_{S\in\T^\Lambda}$ is nonnegative, of class $(D^\Lambda)$, since $|\hat\xi_S|\le2\,\mathbb E[\xi^*\,|\,\Fcal^\Lambda_S]$, and it is aggregated by the $\Lambda$-measurable process $\hat\xi$. Its $\Lambda$-Snell envelope is $\hat U=\hat M-A-C_-$, with the same $(A,C)$ as $U$, the shift by the $\Lambda$-martingale $L^\xi$ leaving the reflection unchanged. These are exactly the hypotheses of \cite[Prop.~2.33]{BankBesslich2019}, applied on the extended horizon of Remark~\ref{rem:horizon} with $Z=\hat\xi$ and $\bar Z=\hat U$. In their notation, $T^\lambda_S$ is the entry time after $S$ of $E^\lambda=\{\lambda\hat U\le\hat\xi\}$, and the proposition gives $A_S=A_{T^\lambda_S}$ a.s.\ for every $S\in\T^\Lambda$ and $\lambda\in(0,1)$.\footnote{Note that $T^\lambda_S$ need not be a $\Lambda$-stopping time \cite[Rem.~2.34]{BankBesslich2019}, which is harmless here since only the identity $A_S=A_{T^\lambda_S}$ is used} Applying this to the countably many pairs $(S,\lambda)=(q,\lambda)$ with $q\in\mathbb Q\cap[0,T]$ and $\lambda\in\mathbb Q\cap(0,1)$ (deterministic times are in $\T^\Lambda$), we find a set $\Omega_0$ of full measure on which:
		\begin{itemize}[leftmargin=*]
			\item $A_q=A_{T^\lambda_q}$ for all such $q,\lambda$;
			\item $U$ and $L^\xi$ are làdlàg.
		\end{itemize}
		
		\emph{Main step.} Fix $\omega\in\Omega_0$. Let $t\in(0,T)$ be a continuity point of both $U$ and $L^\xi$ with $U_t>\bar\xi_t$. Since $L^\xi$ is continuous at $t$, $\overline{\hat\xi}_t=\bar\xi_t+L^\xi_t$, so
		\[
		\hat U_t-\overline{\hat\xi}_t=U_t-\bar\xi_t>0 .
		\]
		As $\hat\xi\ge0$, this forces $\hat U_t>0$, and we can choose $\lambda\in\mathbb Q\cap(0,1)$ with $\lambda\hat U_t>\overline{\hat\xi}_t$. We have $\limsup_{u\to t}\hat\xi_u\le\overline{\hat\xi}_t<\lambda\hat U_t$, and $\hat U_u\to\hat U_t$ as $u\to t$. Hence there is $\delta>0$ such that
		\[
		\lambda\hat U_u>\hat\xi_u\quad\text{for all }u\in(t-\delta,t+\delta).
		\]
		Pick $q\in\mathbb Q\cap(t-\delta,t)$. Then $T^\lambda_q\ge t+\delta$, so $A$ is constant on $[q,t+\delta)$, an open neighbourhood of $t$ in $[q,T]$. Thus $t$ does not belong to the support of the measure $\dd A(\omega)$.
		
		\emph{Conclusion.} The set $\{r:U_r>\bar\xi_r\}$ is contained in the union of three sets:
		\begin{itemize}[leftmargin=*]
			\item the complement of the support of $\dd A$;
			\item the countable set of discontinuities of $U$ and $L^\xi$;
			\item $\{0,T\}$.
		\end{itemize}
		None of them is charged by the continuous measure $\dd A^c\le\dd A$.
	\end{proof}
	
	\begin{remark}[On the form of the continuous Skorokhod condition]\label{rem:Ac-form}
		In the optional case with a general obstacle, Grigorova et al.\ \cite{Grigorova2017} use the condition $\int\1_{\{Y_r>\xi_r\}}\dd A^c_r=0$. We use the condition with the upper semicontinuous envelope $\bar\xi$. Three comments are in order.
		\begin{itemize}[leftmargin=*]
			\item Lemma~\ref{lem:Ac} proves this form directly from El Karoui's identity $A_S=A_{T^\lambda_S}$, for every Meyer $\sigma$-field.
			\item It is exactly what the uniqueness argument requires (Lemma~\ref{lem:K}).
			\item It coincides with the former whenever $\xi=\bar\xi$ off a $\dd A^c$-null set. This is the case, in particular, if the paths of $\xi$ are upper semicontinuous, or if $\xi$ is làdlàg with $\xi\ge\xi_-\vee\xi_+$ outside a countable set.
		\end{itemize}
		We do not claim the stronger form for general Meyer obstacles. Since both forms lead to the same, unique, solution as soon as both hold, nothing is lost.
	\end{remark}
	
	\subsection{Martingale representation of the $\Lambda$-Snell envelope}
	
	\begin{theorem}[The $\Lambda$-Snell envelope is a reflected $\Lambda$-Mertens process]\label{thm:Snell-Mertens}
		Let $\xi$ be an obstacle and let $U=M-A-C_-$ be as in Theorem~\ref{thm:Lambda-Snell}.
		\begin{enumerate}[label=\textup{(\alph*)}]
			\item There are $Z\in\Hcal^2$ and $N\in\Mcal^2_\perp$ with $N_T={}^{\Lambda}\!N_T$ such that
			\[
			U_t=U_0+\int_0^tZ_r\dd W_r+{}^{\Lambda}\!N_t-A_t-C_{t-},\qquad t\in[0,T].
			\]
			In other words, $U$ is a reflected $\Lambda$-Mertens process with characteristics $(0,Z,N,A,C)$ and terminal value $\xi^U=\xi_T$.
			\item The pair $(A,C)$ satisfies (SK1)--(SK3) of Lemma~\ref{lem:K} with $Y=U$.
			\item There is a universal constant $c$ such that
			\[
			\mathbb E\Bigl[\sup_t|U_t|^2+\int_0^T|Z_r|^2\dd r+[N]_T+A_T^2+C_T^2\Bigr]\le c\,\mathbb E[(\xi^*)^2].
			\]
		\end{enumerate}
	\end{theorem}
	
	\begin{proof}
		(a) By Lemma~\ref{lem:GarsiaNeveu} and Theorem~\ref{thm:Lambda-Snell}(b), the random variable $M_T=U_T+A_T+C_T$ belongs to $L^2$, and it is $\Fcal^\Lambda_T$-measurable because $U_T=\xi_T$ and $A_T+C_T$ is $\Fcal_{T-}$-measurable.
		
		Let $m_t:=\mathbb E[M_T\,|\,\Fcal_t]$, a square-integrable càdlàg $\mathbb F$-martingale. For $S\in\T^\Lambda$,
		\[
		\mathbb E[m_S\,|\,\Fcal^\Lambda_S]=\mathbb E[M_T\,|\,\Fcal^\Lambda_S]=M_S,
		\]
		by the $\Lambda$-martingale property of $M$, which is of class $(D^\Lambda)$. Hence $M={}^{\Lambda}m$.
		
		By the Kunita--Watanabe decomposition \cite{Ansel},
		\[
		m=m_0+\int_0^\cdot Z\dd W+N,\qquad Z\in\Hcal^2,\ N\in\Mcal^2_\perp .
		\]
		Since $m_0=\mathbb E[M_T\,|\,\Fcal_0]=M_0=U_0$ (recall $\Fcal^\Lambda_0=\Fcal_0$) and $\int Z\dd W$ is continuous,
		\[
		M={}^{\Lambda}m=U_0+\int_0^\cdot Z\dd W+{}^{\Lambda}N .
		\]
		Finally, $m_T=M_T$ is $\Fcal^\Lambda_T$-measurable, so ${}^{\Lambda}m_T=m_T$, which gives ${}^{\Lambda}N_T=N_T$. Hence
		\[
		\xi^U=U_T+N_T-{}^{\Lambda}N_T=\xi_T .
		\]
		
		(b) (SK1) is the domination $U\ge\xi$. The jump parts of (SK2) and (SK3) are the support inclusions of Theorem~\ref{thm:Lambda-Snell}(c), and the continuous part of (SK2) is Lemma~\ref{lem:Ac}.
		
		(c) We have
		\[
		\mathbb E\int|Z|^2\dd r+\mathbb E[N]_T\le\mathbb E[m_T^2]=\mathbb E[M_T^2]\le2\,\mathbb E[U_T^2]+2\,\mathbb E[(A_T+C_T)^2].
		\]
		Combine this with Theorem~\ref{thm:Lambda-Snell}(b) and Lemma~\ref{lem:GarsiaNeveu}.
	\end{proof}
	
	\begin{remark}[On the ingredients]\label{rem:Snell-ingredients}
		No recollement theorem in the sense of Dellacherie and Lenglart \cite{DellacherieLenglart1981,DellacherieLenglart1982} is needed in Theorems~\ref{thm:Lambda-Snell} and~\ref{thm:Snell-Mertens}. Aggregation of the $\T^\Lambda$-system is automatic for $\Lambda$-supermartingale systems \cite[Prop.~2.26(i)]{BankBesslich2019}, and the identity $\Fcal^\Lambda_{t+}=\Fcal_t$ holds under (A$_\Lambda$) without further assumptions \cite[Lemma~3.1]{BankBesslich2019}. The only genuinely new ingredients are the following:
		\begin{itemize}[leftmargin=*]
			\item the $L^2$ bound of Lemma~\ref{lem:GarsiaNeveu}, a Garsia--Neveu argument on the filtration $(\Fcal^\Lambda_t)$, which is not right-continuous;
			\item the identity ${}^{\Lambda}N_T=N_T$, which makes the terminal condition exact;
			\item Lemma~\ref{lem:Ac}.
		\end{itemize}
	\end{remark}
	
	\section{$\Lambda$-reflected BSDEs with a given driver process}\label{sec:LambdaRBSDE}
	
	We now define $\Lambda$-reflected BSDEs and solve them when the driver does not depend on the solution. The general Lipschitz case is reduced to this one in Section~\ref{sec:Lipschitz}.
	
	\begin{definition}[$\Lambda$-RBSDE]\label{def:LambdaRBSDE}
		Let $\xi$ be an obstacle and $f$ a driver satisfying (A$_f$). A \emph{solution of the $\Lambda$-RBSDE with data $(f,\xi)$} is a quintuple $(Y,Z,N,A,C)$ with the following properties.
		\begin{enumerate}[label=\textup{(\roman*)}]
			\item $Y$ is $\Lambda$-measurable with $\mathbb E[\sup_t|Y_t|^2]<\infty$; $Z\in\Hcal^2$; $N\in\Mcal^2_\perp$.
			\item $A$ is predictable, càdlàg and nondecreasing with $A_0=0$. $C$ is $\Lambda$-measurable, right-continuous, nondecreasing and purely discontinuous, with $C_{0-}=0$ and $\Delta C_T=0$. Both $A_T$ and $C_T$ are in $L^2$.
			\item For all $t\in[0,T]$, a.s.,
			\begin{equation}\label{eq:LambdaRBSDE}
				Y_t=\xi_T+\int_t^Tf(r,Y_r,Z_r)\dd r-\int_t^TZ_r\dd W_r-\bigl(N_T-{}^{\Lambda}\!N_t\bigr)+(A_T-A_t)+(C_{T-}-C_{t-}).
			\end{equation}
			\item \textup{(SK1)} $Y_S\ge\xi_S$ for every $S\in\T^\Lambda$.
			\item \textup{(SK2)} $\displaystyle\int_0^T\1_{\{Y_r>\bar\xi_r\}}\dd A^c_r=0$, and $(Y_{\tau-}-\xi^{\leftarrow}_\tau)\Delta A_\tau=0$ for every predictable stopping time $\tau$.
			\item \textup{(SK3)} $(Y_S-\xi_S)\Delta C_S=0$ for every $S\in\T^\Lambda$.
		\end{enumerate}
	\end{definition}
	
	Several remarks on this definition are in order.
	\begin{itemize}[leftmargin=*]
		\item \emph{Relation with Section~\ref{sec:Ito-Mertens}.} By (iii), $Y$ is a reflected $\Lambda$-Mertens process with characteristics $(f(\cdot,Y,Z),Z,N,A,C)$ and terminal value $\xi^Y=\xi_T$; compare \eqref{eq:Lambda-Mertens-backward}. At $t=T$, \eqref{eq:LambdaRBSDE} reads $Y_T=\xi_T-(N_T-{}^{\Lambda}N_T)$. Here $Y_T-\xi_T$ is $\Fcal^\Lambda_T$-measurable while $N_T-{}^{\Lambda}N_T$ has zero $\Fcal^\Lambda_T$-conditional expectation. Hence both vanish: $Y_T=\xi_T$ and $N_T={}^{\Lambda}N_T$.
		\item \emph{Equivalent form.} By Lemma~\ref{lem:esssup-sup}, (iii) is equivalent to the same identity at every $S\in\T^\Lambda$.
		\item \emph{The term ${}^{\Lambda}\!N_t$.} The term ${}^{\Lambda}\!N_t$, rather than $N_t$, is forced by $\Lambda$-measurability of $Y$. With $N_t$ the right-hand side would be optional but not $\Lambda$-measurable (Remark~\ref{rem:why-projection}).
		\item \emph{Endpoints.} For $\Lambda=\Ocal(\mathbb F)$ one recovers the RBSDE of \cite{Grigorova2017}, with the continuous Skorokhod condition in the form of Remark~\ref{rem:Ac-form}. For $\Lambda=\Pcal(\mathbb F)$, one has ${}^{\Pcal}N=N_-$ and the predictable formulation of \cite{Bouhadou2021}.
	\end{itemize}
	
	\begin{theorem}[Given driver process]\label{thm:frozen}
		Let $\xi$ be an obstacle and let $g$ be a progressively measurable process with $\mathbb E\int_0^T|g_r|^2\dd r<\infty$. Consider the $\Lambda$-RBSDE with data $(g,\xi)$, i.e.\ with $f(r,y,z):=g_r$.
		\begin{enumerate}[label=\textup{(\alph*)}]
			\item \emph{Existence, uniqueness, representation.} There is a unique solution $(Y,Z,N,A,C)$. For every $S\in\T^\Lambda$,
			\begin{equation}\label{eq:frozen-Snell}
				Y_S=\esssup_{\tau\in\T^\Lambda_S}\mathbb E\Bigl[\xi_\tau+\int_S^\tau g_r\dd r\ \Big|\ \Fcal^\Lambda_S\Bigr].
			\end{equation}
			\item \emph{Bounds.} There is a universal constant $c$ such that
			\[
			\mathbb E\Bigl[\sup_t|Y_t|^2+\int_0^T|Z_r|^2\dd r+[N]_T+A_T^2+C_T^2\Bigr]\le c\,\Bigl(\mathbb E[(\xi^*)^2]+T\,\mathbb E\int_0^T|g_r|^2\dd r\Bigr).
			\]
			\item \emph{Stability.} Let $(Y^i,\dots)$ be the solutions with data $(g^i,\xi^i)$, $i=1,2$. Then
			\[
			|Y^1_S-Y^2_S|\le\mathbb E\Bigl[\sup_t|\xi^1_t-\xi^2_t|+\int_0^T|g^1_r-g^2_r|\dd r\ \Big|\ \Fcal^\Lambda_S\Bigr]\quad\text{for all } S\in\T^\Lambda,
			\]
			and
			\[
			\mathbb E\Bigl[\sup_t|Y^1_t-Y^2_t|^2\Bigr]\le8\,\mathbb E\Bigl[\sup_t|\xi^1_t-\xi^2_t|^2\Bigr]+8T\,\mathbb E\int_0^T|g^1_r-g^2_r|^2\dd r .
			\]
			If $\xi^1=\xi^2$, the conditional estimate \eqref{eq:apriori-cond} of Proposition~\ref{prop:apriori} holds in addition.
		\end{enumerate}
	\end{theorem}
	
	\begin{proof}
		\emph{Existence.} Let $G_t:=\int_0^tg_r\dd r$. This process is continuous and adapted, hence predictable and $\Lambda$-measurable. Put
		\[
		\eta:=\xi+G .
		\]
		Then $\eta$ is an obstacle with $\mathbb E[(\eta^*)^2]\le2\,\mathbb E[(\xi^*)^2]+2T\,\mathbb E\int_0^T|g|^2\dd r$. Since $G$ is continuous,
		\[
		\eta^{\leftarrow}=\xi^{\leftarrow}+G\quad\text{and}\quad\bar\eta=\bar\xi+G .
		\]
		Let $U$ be the $\Lambda$-Snell envelope of $\eta$, with the representation of Theorem~\ref{thm:Snell-Mertens}:
		\[
		U=U_0+\int Z\dd W+{}^{\Lambda}N-A-C_- .
		\]
		Define $Y:=U-G$. Then
		\[
		Y_t=Y_0-\int_0^tg_r\dd r+\int_0^tZ_r\dd W_r+{}^{\Lambda}\!N_t-A_t-C_{t-}.
		\]
		Moreover $Y_T=U_T-G_T=\eta_T-G_T=\xi_T$ and ${}^{\Lambda}N_T=N_T$. Writing the last display between $t$ and $T$ gives \eqref{eq:LambdaRBSDE}.
		
		The Skorokhod conditions for $(Y,A,C)$ relative to $\xi$ are those of $(U,A,C)$ relative to $\eta$ (Theorem~\ref{thm:Snell-Mertens}(b)), because subtracting the continuous process $G$ preserves all the relations involved:
		\[
		U\ge\eta\iff Y\ge\xi,\quad
		U_-=\eta^{\leftarrow}\iff Y_-=\xi^{\leftarrow},\quad
		U=\eta\iff Y=\xi,\quad
		U>\bar\eta\iff Y>\bar\xi .
		\]
		Finally, $\mathbb E[\sup|Y|^2]<\infty$ by Theorem~\ref{thm:Lambda-Snell}(b).
		
		\emph{Representation.} For $S\in\T^\Lambda$,
		\[
		Y_S=U_S-G_S=\esssup_{\tau\in\T^\Lambda_S}\mathbb E\bigl[\xi_\tau+G_\tau-G_S\,\big|\,\Fcal^\Lambda_S\bigr],
		\]
		using that $G_S$ is $\Fcal^\Lambda_S$-measurable. This is \eqref{eq:frozen-Snell} for the solution just constructed.
		
		\emph{Uniqueness.} Let $(Y',Z',N',A',C')$ be another solution. Then $Y$ and $Y'$ are reflected $\Lambda$-Mertens processes with the same characteristic $g$ and the same terminal value $\xi_T$. Both satisfy (SK1)--(SK3), so Lemma~\ref{lem:K} yields (K) for $Y-Y'$. Corollary~\ref{cor:uniq-characteristics} then gives $(Y',Z',N',A',C')=(Y,Z,N,A,C)$. In particular every solution satisfies \eqref{eq:frozen-Snell}.
		
		\emph{(b)} Apply Theorem~\ref{thm:Snell-Mertens}(c) to $\eta$. The term $\mathbb E[\sup|G|^2]\le T\,\mathbb E\int|g|^2$ accounts for the passage from $U$ to $Y$.
		
		\emph{(c)} For every $\tau\in\T^\Lambda_S$,
		\[
		\Bigl|\mathbb E\Bigl[\xi^1_\tau+\int_S^\tau g^1\dd r\,\Big|\,\Fcal^\Lambda_S\Bigr]-\mathbb E\Bigl[\xi^2_\tau+\int_S^\tau g^2\dd r\,\Big|\,\Fcal^\Lambda_S\Bigr]\Bigr|\le\mathbb E[X\,|\,\Fcal^\Lambda_S],
		\qquad
		X:=\sup_t|\delta\xi_t|+\int_0^T|\delta g_r|\dd r .
		\]
		Since $|\esssup_\tau a_\tau-\esssup_\tau b_\tau|\le\esssup_\tau|a_\tau-b_\tau|$, \eqref{eq:frozen-Snell} gives the conditional bound. Thus $|\delta Y_S|\le{}^{\Lambda}X_S$ for all $S\in\T^\Lambda$, where ${}^{\Lambda}X$ denotes the $\Lambda$-projection of the process constantly equal to $X$. By Lemma~\ref{lem:esssup-sup}, $|\delta Y|\le{}^{\Lambda}X$ up to evanescence. Lemma~\ref{lem:Doob-Lambda} then gives
		\[
		\mathbb E[\sup|\delta Y|^2]\le4\,\mathbb E[X^2],
		\]
		and $\mathbb E[X^2]\le2\,\mathbb E[\sup|\delta\xi|^2]+2T\,\mathbb E\int|\delta g|^2$. The last assertion is Proposition~\ref{prop:apriori} combined with Lemma~\ref{lem:K}.
	\end{proof}
	
	\begin{corollary}[Optimal stopping and $\Lambda$-martingale property]\label{cor:frozen-stopping}
		In the setting of Theorem~\ref{thm:frozen}, let $S\in\T^\Lambda$, $\lambda\in(0,1)$ and $\varepsilon>0$.
		\begin{enumerate}[label=\textup{(\alph*)}]
			\item The process $Y+\int_0^\cdot g\dd r$ is the smallest $\Lambda$-supermartingale dominating $\xi+\int_0^\cdot g\dd r$.
			\item A time $\tau^*\in\T^\Lambda_S$ is optimal in \eqref{eq:frozen-Snell} if and only if both of the following hold:
			\begin{itemize}[leftmargin=*]
				\item $Y_{\tau^*}=\xi_{\tau^*}$ a.s.;
				\item $A_{\tau^*}=A_S$ and $C_{\tau^*-}=C_{S-}$ a.s.
			\end{itemize}
			\item In general an optimal $\tau^*$ need not exist in $\T^\Lambda_S$. The value \eqref{eq:frozen-Snell} is attained by a divided stopping time (Section~\ref{sec:divided}).
		\end{enumerate}
	\end{corollary}
	
	\begin{proof}
		(a) is Theorem~\ref{thm:Lambda-Snell}(a) applied to $\eta$.
		
		(b) Let $U=Y+G$ and $\eta=\xi+G$ as in the proof of Theorem~\ref{thm:frozen}, and put $K:=A+C_-$. Since $U=M-K$ with $M$ a $\Lambda$-martingale,
		\[
		\mathbb E[U_{\tau^*}\,|\,\Fcal^\Lambda_S]=U_S-\mathbb E[K_{\tau^*}-K_S\,|\,\Fcal^\Lambda_S].
		\]
		
		\emph{Sufficiency.} If $K_{\tau^*}=K_S$ and $U_{\tau^*}=\eta_{\tau^*}$, then $\mathbb E[\eta_{\tau^*}\,|\,\Fcal^\Lambda_S]=U_S$, so $\tau^*$ is optimal.
		
		\emph{Necessity.} If $\tau^*$ is optimal, then
		\[
		U_S=\mathbb E[\eta_{\tau^*}\,|\,\Fcal^\Lambda_S]\le\mathbb E[U_{\tau^*}\,|\,\Fcal^\Lambda_S]\le U_S .
		\]
		Hence $\mathbb E[U_{\tau^*}-\eta_{\tau^*}\,|\,\Fcal^\Lambda_S]=0$ and $\mathbb E[K_{\tau^*}-K_S\,|\,\Fcal^\Lambda_S]=0$. Both integrands are nonnegative, so both vanish a.s. Since $A$ and $C_-$ are nondecreasing, $K_{\tau^*}=K_S$ is equivalent to $A_{\tau^*}=A_S$ and $C_{\tau^*-}=C_{S-}$. Finally, $U_{\tau^*}=\eta_{\tau^*}$ is equivalent to $Y_{\tau^*}=\xi_{\tau^*}$.
		
		(c) is discussed in Section~\ref{sec:divided}, following \cite[Def.~2.36, Th.~2.39--2.40]{BankBesslich2019}.
	\end{proof}
	
	\begin{remark}[What the frozen case already contains]\label{rem:frozen-new}
		\begin{enumerate}[label=(\alph*),leftmargin=*]
			\item \emph{Uniqueness.} Theorem~\ref{thm:frozen} requires no recollement or aggregation hypothesis. In the optional theory, uniqueness follows directly from Itô's formula. Here uniqueness needs Lemma~\ref{lem:dual-Lambda} to remove the coupling between the right jumps $\Delta C$ and the discrepancy $N-{}^{\Lambda}N$.
			\item \emph{The terminal identity.} ${}^{\Lambda}N_T=N_T$ reflects the fact that a Meyer obstacle is $\Fcal^\Lambda_T$-measurable at the horizon. For a terminal condition $\zeta\in L^2(\Fcal_T)$ that is not $\Fcal^\Lambda_T$-measurable, one keeps $\widetilde Y_T=\zeta$ and $Y_T=\mathbb E[\zeta\,|\,\Fcal^\Lambda_T]$, as in the non-reflected $\Lambda$-BSDE \eqref{eq:LambdaBSDE}.
		\end{enumerate}
	\end{remark}
	
	\section{Lipschitz drivers and nonlinear $\Lambda$-optimal stopping}\label{sec:Lipschitz}
	
	This section solves the $\Lambda$-RBSDE for a general Lipschitz driver and identifies its solution with the value of a nonlinear optimal stopping problem along $\T^\Lambda$, in which payoffs are evaluated by the $\Lambda$-nonlinear expectation of Section~\ref{sec:Lambda-expectation}. In this way the backward equation (Sections~\ref{sec:linear-Snell}--\ref{sec:Ito-Mertens}) and the time-consistent evaluation (Section~\ref{sec:Lambda-expectation}) are tied together. The link is a linear representation of the gap $Y_S-\Ecal^{f,\Lambda}_{S,\tau}[\xi_\tau]$ (Lemma~\ref{lem:gap}). This representation rests on two facts:
	\begin{itemize}[leftmargin=*]
		\item the optional lift of Section~\ref{sec:Ito-Mertens};
		\item the invariance of $\Ecal^{f,\Lambda}$ under $\Fcal^\Lambda_\tau$-null perturbations of the payoff (Lemma~\ref{lem:null-perturbation}).
	\end{itemize}
	Throughout, (A$_\Lambda$) and (A$_f$) are in force, $\xi$ is an obstacle, and $\beta=2L+L^2$ as in Section~\ref{sec:Lambda-expectation}.
	
	\subsection{Existence, uniqueness and estimates}
	
	For $\gamma>0$, let $\mathbb B_\gamma$ be the space of pairs $(U,V)$ of progressively measurable processes, valued in $\mathbb R\times\mathbb R^d$ and identified $\dd\mathbb P\otimes\dd r$-a.e., with
	\[
	\|(U,V)\|_\gamma^2:=\mathbb E\int_0^Te^{\gamma r}\bigl(|U_r|^2+|V_r|^2\bigr)\dd r<\infty .
	\]
	It is a Hilbert space.
	
	\begin{theorem}[Well-posedness]\label{thm:Lipschitz}
		The $\Lambda$-RBSDE of Definition~\ref{def:LambdaRBSDE} with data $(f,\xi)$ has a unique solution $(Y,Z,N,A,C)$.
	\end{theorem}
	
	\begin{proof}
		\emph{The Picard map.} For $(U,V)\in\mathbb B_\gamma$, the process $g^{U,V}_r:=f(r,U_r,V_r)$ is progressively measurable and satisfies
		\[
		\mathbb E\int_0^T|g^{U,V}_r|^2\dd r\le3\,\mathbb E\int_0^T\bigl(|f(r,0,0)|^2+L^2|U_r|^2+L^2|V_r|^2\bigr)\dd r<\infty .
		\]
		By Theorem~\ref{thm:frozen}, the $\Lambda$-RBSDE with data $(g^{U,V},\xi)$ has a unique solution $(Y,Z,N,A,C)$. Put $\Phi(U,V):=(Y,Z)\in\mathbb B_\gamma$.
		
		\emph{Contraction.} Let $(U^i,V^i)\in\mathbb B_\gamma$ with images $(Y^i,Z^i)$, $i=1,2$. Both images are reflected $\Lambda$-Mertens processes with the same terminal value $\xi_T$, satisfying (SK1)--(SK3) with the same obstacle. By Lemma~\ref{lem:K} and \eqref{eq:apriori-L2},
		\[
		\mathbb E\int_0^Te^{\gamma r}\bigl(\tfrac\gamma2|\delta Y_r|^2+|\delta Z_r|^2\bigr)\dd r
		\le\frac2\gamma\,\mathbb E\int_0^Te^{\gamma r}|\delta g_r|^2\dd r
		\le\frac{4L^2}\gamma\,\|(\delta U,\delta V)\|_\gamma^2 ,
		\]
		since $|\delta g|^2\le2L^2(|\delta U|^2+|\delta V|^2)$. For $\gamma\ge\max(2,8L^2)$ this gives
		\[
		\|\Phi(U^1,V^1)-\Phi(U^2,V^2)\|_\gamma\le\tfrac1{\sqrt2}\,\|(U^1,V^1)-(U^2,V^2)\|_\gamma .
		\]
		
		\emph{Existence.} Let $(U,V)$ be the fixed point of $\Phi$, and let $(Y,Z,N,A,C)$ be the solution with data $(g^{U,V},\xi)$. Then $(Y,Z)=(U,V)$ $\dd\mathbb P\otimes\dd r$-a.e., so
		\[
		g^{U,V}_r=f(r,Y_r,Z_r)\quad\dd\mathbb P\otimes\dd r\text{-a.e.}
		\]
		Hence $(Y,Z,N,A,C)$ solves the $\Lambda$-RBSDE with data $(f,\xi)$.
		
		\emph{Uniqueness.} Let $(Y',Z',N',A',C')$ be another solution. It solves the frozen equation with $g=g^{Y',Z'}$. By the uniqueness part of Theorem~\ref{thm:frozen}, $(Y',Z')=\Phi(Y',Z')$, so $(Y',Z')=(Y,Z)$ in $\mathbb B_\gamma$. Consequently $g^{Y',Z'}=g^{Y,Z}$, and Theorem~\ref{thm:frozen} again gives equality of all components.
	\end{proof}
	
	\begin{proposition}[Estimates]\label{prop:Lipschitz-estimates}
		\begin{enumerate}[label=\textup{(\alph*)}]
			\item There is a constant $c=c(L,T)$ such that the solution of Theorem~\ref{thm:Lipschitz} satisfies
			\[
			\mathbb E\Bigl[\sup_t|Y_t|^2+\int_0^T|Z_r|^2\dd r+[N]_T+A_T^2+C_T^2\Bigr]\le c\,\Bigl(\mathbb E[(\xi^*)^2]+\mathbb E\int_0^T|f(r,0,0)|^2\dd r\Bigr).
			\]
			\item Let $(Y^i,Z^i,N^i,A^i,C^i)$ be the solutions with data $(f^i,\xi^i)$, $i=1,2$, where $f^1,f^2$ satisfy (A$_f$) with the same $L$. Put
			\[
			\Delta f_r:=f^1(r,Y^2_r,Z^2_r)-f^2(r,Y^2_r,Z^2_r),\qquad
			\Psi:=\Bigl\|\sum_{i=1,2}(A^i_T+C^i_T)\Bigr\|_{L^2}.
			\]
			Then
			\[
			\mathbb E\Bigl[\sup_t|\delta Y_t|^2+\int_0^T|\delta Z_r|^2\dd r+[\delta N]_T\Bigr]
			\le c\Bigl(\mathbb E\bigl[\sup_t|\delta\xi_t|^2\bigr]+\mathbb E\int_0^T|\Delta f_r|^2\dd r+\Psi\,\bigl\|\sup_t|\delta\xi_t|\bigr\|_{L^2}\Bigr).
			\]
			If $\xi^1=\xi^2$, the last term vanishes.
		\end{enumerate}
	\end{proposition}
	
	\begin{proof}
		(a) Fix $\gamma=\max(2,8L^2)$ and let $(Y^0,Z^0):=\Phi(0,0)$. By the contraction property,
		\[
		\|(Y,Z)\|_\gamma\le\|(Y^0,Z^0)\|_\gamma+\tfrac1{\sqrt2}\|(Y,Z)\|_\gamma .
		\]
		By Theorem~\ref{thm:frozen}(b) with $g=f(\cdot,0,0)$, $\|(Y^0,Z^0)\|_\gamma^2$ is bounded by a constant times the data. This bounds $\mathbb E\int|f(r,Y_r,Z_r)|^2\dd r$, and Theorem~\ref{thm:frozen}(b) with $g=f(\cdot,Y,Z)$ gives the claim.
		
		(b) Apply \eqref{eq:energy} to $\delta Y$ with $\sigma=0$, $\rho=T$ and $\gamma\ge2$, and take expectations.
		
		\emph{Terms that vanish.} The stochastic integrals and the coupling term vanish exactly as in the proof of Proposition~\ref{prop:apriori}; the vanishing of the coupling term does not use (K).
		
		\emph{Reflection terms.} (K) is no longer available, so we bound the reflection terms by Step~2 of the proof of Lemma~\ref{lem:K}. Pathwise,
		\[
		\delta Y_{r-}\dd A^{1,c}_r\le(\bar\xi^1_r-\bar\xi^2_r)\dd A^{1,c}_r,\qquad
		\delta Y_{r-}\Delta A^1_r\le(\xi^{1,\leftarrow}_r-\xi^{2,\leftarrow}_r)\Delta A^1_r,\qquad
		\delta Y_r\Delta C^1_r\le\delta\xi_r\,\Delta C^1_r .
		\]
		Each bracket is bounded by $\sup_s|\delta\xi_s|$, and symmetrically for the index~$2$. Hence the reflection terms are bounded by $2e^{\gamma T}\sup_s|\delta\xi_s|\sum_i(A^i_T+C^i_T)$.
		
		\emph{Driver term.} With $|\delta g|^2\le4L^2(|\delta Y|^2+|\delta Z|^2)+2|\Delta f|^2$ and Young's inequality, for $\gamma\ge\max(2,16L^2)$,
		\[
		\tfrac12\|(\delta Y,\delta Z)\|_\gamma^2+\mathbb E\int e^{\gamma r}\dd[\delta N]_r
		\le e^{\gamma T}\,\mathbb E|\delta\xi_T|^2+\tfrac4\gamma\,\mathbb E\int e^{\gamma r}|\Delta f_r|^2\dd r+2e^{\gamma T}\,\Psi\,\bigl\|\sup|\delta\xi|\bigr\|_{L^2}.
		\]
		
		\emph{Maximal bound.} Theorem~\ref{thm:frozen}(c) with $g^i=f^i(\cdot,Y^i,Z^i)$ gives
		\[
		\mathbb E[\sup|\delta Y|^2]\le8\,\mathbb E[\sup|\delta\xi|^2]+8T\,\mathbb E\int|\delta g|^2\dd r .
		\]
		The last integral is controlled by the previous display. If $\xi^1=\xi^2$, the reflection terms are $\le0$ by Lemma~\ref{lem:K}, and the $\Psi$-term disappears.
	\end{proof}
	
	\subsection{Invariance under $\Fcal^\Lambda_\tau$-null perturbations}
	
	\begin{lemma}\label{lem:null-perturbation}
		Let $S\le\tau$ in $\T^\Lambda$, and let $X,D\in L^2(\Fcal_\tau)$ with $\mathbb E[D\,|\,\Fcal^\Lambda_\tau]=0$. Then, for every $\mathbb F$-stopping time $\sigma\le\tau$,
		\[
		\Ecal^f_{\sigma,\tau}[X+D]=\Ecal^f_{\sigma,\tau}[X]+D\1_{\{\sigma=\tau\}} .
		\]
		In particular,
		\[
		\Ecal^{f,\Lambda}_{S,\tau}[X+D]=\Ecal^{f,\Lambda}_{S,\tau}[X].
		\]
	\end{lemma}
	
	\begin{proof}
		The argument is that of Steps~1--4 in the proof of Theorem~\ref{thm:Lambda-expectation}(iv), with $\theta$ replaced by $\tau$. In short:
		\begin{itemize}[leftmargin=*]
			\item $\mathbb E[D\,|\,\Fcal_{\tau-}]=0$ because $\Fcal_{\tau-}\subseteq\Fcal^\Lambda_\tau$, so $m:=D\1_{\llbracket\tau,T\rrbracket}\in\Mcal^2_\perp$.
			\item If $(y,z,n)$ solves \eqref{eq:BSDE-general} with data $(f^\tau,X)$, then $(y+m,\,z,\,n+m)$ solves it with data $(f^\tau,X+D)$, because $y+m=y$ on $\llbracket0,\tau\llbracket$.
			\item Finally, $\{S=\tau\}\in\Fcal^\Lambda_S\subseteq\Fcal^\Lambda_\tau$ gives $\mathbb E[D\1_{\{S=\tau\}}\,|\,\Fcal^\Lambda_S]=0$. \qedhere
		\end{itemize}
	\end{proof}
	
	\subsection{The gap formula and nonlinear optimal stopping}
	
	Let $(Y,Z,N,A,C)$ be the solution of Theorem~\ref{thm:Lipschitz}. For $S\le\tau$ in $\T^\Lambda$, write
	\[
	\int_{[S,\tau]}H\dd K:=\int_{]S,\tau]}H_r\dd A_r+\sum_{S\le r<\tau}H_r\,\Delta C_r .
	\]
	This is the integral against the increments of $K:=A+C_-$ on $\llbracket S,\tau\rrbracket$. Note that $K_\tau-K_S=(A_\tau-A_S)+(C_{\tau-}-C_{S-})$.
	
	\begin{lemma}[Gap formula]\label{lem:gap}
		Let $S\le\tau$ in $\T^\Lambda$ and $X\in L^2(\Fcal_\tau)$. There is a continuous adapted process $\Gamma^S>0$ on $\llbracket S,\tau\rrbracket$ such that $\Gamma^S_S=1$,
		\[
		\mathbb E\Bigl[\sup_{S\le r\le\tau}(\Gamma^S_r)^2\,\Big|\,\Fcal_S\Bigr]\le4e^{\beta T},
		\]
		and
		\begin{equation}\label{eq:gap}
			Y_S-\Ecal^{f,\Lambda}_{S,\tau}[X]
			=\mathbb E\Bigl[\Gamma^S_\tau\,(Y_\tau-X)+\int_{[S,\tau]}\Gamma^S\dd K\ \Big|\ \Fcal^\Lambda_S\Bigr].
		\end{equation}
	\end{lemma}
	
	\begin{proof}
		\emph{Setting.} Let $\widetilde Y=Y+N-{}^{\Lambda}N$ be the optional lift and $D:=N_\tau-{}^{\Lambda}N_\tau$, so that $\widetilde Y_\tau=Y_\tau+D$ and $\mathbb E[D\,|\,\Fcal^\Lambda_\tau]=0$. On $\llbracket S,\tau\rrbracket$, Lemma~\ref{lem:lift}(a) and \eqref{eq:LambdaRBSDE} give
		\[
		\widetilde Y_t=\widetilde Y_\tau+\int_t^\tau f(r,Y_r,Z_r)\dd r-\int_t^\tau Z_r\dd W_r-(N_\tau-N_t)+(K_\tau-K_t).
		\]
		Let $(y,z,n)$ solve \eqref{eq:BSDE-general} with data $(f^\tau,X+D)$, and put $\delta:=\widetilde Y-y$ on $\llbracket S,\tau\rrbracket$. Then $\delta_\tau=Y_\tau-X$.
		
		\emph{Linearization.} Since $\widetilde Y_r=Y_r$ for all but countably many $r$, we can define, as in Proposition~\ref{prop:linearization},
		\[
		f(r,Y_r,Z_r)-f(r,y_r,z_r)=a_r\delta_r+b_r\cdot(Z_r-z_r),
		\qquad |a|,|b|\le L .
		\]
		Put $\Gamma^S_t:=\exp(\int_S^ta_u\dd u)\,\mathcal E(\int_S^\cdot b\dd W)_t$. The process $\delta$ is a strong optional semimartingale whose only non-càdlàg component is $-(C_{\cdot-}-C_{S-})$, and $\Gamma^S$ is continuous. Theorem~\ref{thm:GL} for $F(x_1,x_2)=x_1x_2$ applied to $(\Gamma^S,\delta)$, together with $[W,N-n]=0$, gives
		\[
		\Gamma^S_\tau\delta_\tau-\delta_S=-\int_{[S,\tau]}\Gamma^S\dd K+\mathcal L_\tau-\mathcal L_S ,
		\]
		where $\mathcal L$ is a uniformly integrable martingale. The right jumps $-\Delta C_r$ of $\delta$ contribute $-\Gamma^S_r\Delta C_r$, because $\Gamma^S$ is continuous. Taking $\mathbb E[\,\cdot\,|\,\Fcal_S]$,
		\[
		\widetilde Y_S-y_S=\mathbb E\Bigl[\Gamma^S_\tau(Y_\tau-X)+\int_{[S,\tau]}\Gamma^S\dd K\ \Big|\ \Fcal_S\Bigr].
		\]
		
		\emph{Projection.} Take $\mathbb E[\,\cdot\,|\,\Fcal^\Lambda_S]$. We have $\mathbb E[\widetilde Y_S\,|\,\Fcal^\Lambda_S]=Y_S$ by Lemma~\ref{lem:lift}(b), and
		\[
		\mathbb E[y_S\,|\,\Fcal^\Lambda_S]=\Ecal^{f,\Lambda}_{S,\tau}[X+D]=\Ecal^{f,\Lambda}_{S,\tau}[X]
		\]
		by Lemma~\ref{lem:null-perturbation}. This gives \eqref{eq:gap}.
		
		\emph{Moment bound.} We have $\Gamma^S\le e^{LT}\mathcal E(\int_S^\cdot b\dd W)$. Doob's inequality and the computation in the proof of Proposition~\ref{prop:linearization} give
		\[
		\mathbb E[\sup(\Gamma^S)^2\,|\,\Fcal_S]\le4e^{2LT}e^{L^2T}=4e^{\beta T}. \qedhere
		\]
	\end{proof}
	
	\begin{theorem}[Nonlinear $\Lambda$-optimal stopping]\label{thm:nonlinear-stopping}
		Let $(Y,Z,N,A,C)$ be the solution of the $\Lambda$-RBSDE with data $(f,\xi)$.
		\begin{enumerate}[label=\textup{(\alph*)}]
			\item \emph{Value.} For every $S\in\T^\Lambda$,
			\begin{equation}\label{eq:nonlinear-value}
				Y_S=\esssup_{\tau\in\T^\Lambda_S}\Ecal^{f,\Lambda}_{S,\tau}[\xi_\tau].
			\end{equation}
			\item \emph{Nonlinear Snell envelope.} $Y$ is the smallest $\Ecal^{f,\Lambda}$-supermartingale (Definition~\ref{def:Ef-supermartingale}) dominating $\xi$.
			\item \emph{Optimality criterion.} A time $\tau^*\in\T^\Lambda_S$ attains the supremum in \eqref{eq:nonlinear-value} if and only if both of the following hold:
			\begin{itemize}[leftmargin=*]
				\item $Y_{\tau^*}=\xi_{\tau^*}$ a.s.;
				\item $A_{\tau^*}=A_S$ and $C_{\tau^*-}=C_{S-}$ a.s.
			\end{itemize}
			In that case $(Y_{t\wedge\tau^*})$ is an $\Ecal^{f,\Lambda}$-martingale on $\llbracket S,\tau^*\rrbracket$.
			\item \emph{$\varepsilon$-optimality.} There is a sequence $(\tau_n)\subseteq\T^\Lambda_S$ such that
			\[
			\mathbb E\bigl[Y_S-\Ecal^{f,\Lambda}_{S,\tau_n}[\xi_{\tau_n}]\bigr]\to0 .
			\]
		\end{enumerate}
	\end{theorem}
	
	\begin{proof}
		\emph{(a), inequality $\ge$.} By \eqref{eq:gap} with $X=\xi_\tau\le Y_\tau$, the right-hand side is nonnegative, since $\Gamma^S>0$ and $K$ is nondecreasing. Hence $Y_S\ge\Ecal^{f,\Lambda}_{S,\tau}[\xi_\tau]$ for every $\tau\in\T^\Lambda_S$.
		
		\emph{(a) and (d), inequality $\le$.} We start from the linear problem behind $Y$. By Theorem~\ref{thm:frozen}, $Y$ solves the frozen equation with $g_r=f(r,Y_r,Z_r)$. With $\eta:=\xi+\int_0^\cdot g\dd r$, the process $U:=Y+\int_0^\cdot g\dd r$ is the $\Lambda$-Snell envelope of $\eta$, and $U=M-K$ with $M$ a $\Lambda$-martingale.
		
		\emph{Construction of $(\tau_n)$.} The family $\{\mathbb E[\eta_\tau\,|\,\Fcal^\Lambda_S]:\tau\in\T^\Lambda_S\}$ is upward directed. Indeed, for $\tau,\tau'\in\T^\Lambda_S$ and
		\[
		B:=\{\mathbb E[\eta_\tau\,|\,\Fcal^\Lambda_S]\ge\mathbb E[\eta_{\tau'}\,|\,\Fcal^\Lambda_S]\}\in\Fcal^\Lambda_S,
		\]
		the time $\tau_B$ lies in $\T^\Lambda_S$ by Lemma~\ref{lem:FLambdaS}(d) and realizes the maximum. Hence there are $\tau_n\in\T^\Lambda_S$ with $\mathbb E[\eta_{\tau_n}\,|\,\Fcal^\Lambda_S]\uparrow U_S$, and therefore $\mathbb E[U_S-\eta_{\tau_n}]\to0$.
		
		\emph{The gaps.} Put
		\[
		\mathrm{gap}_n:=(Y_{\tau_n}-\xi_{\tau_n})+(K_{\tau_n}-K_S)\ge0 .
		\]
		Since $U_S=\mathbb E[U_{\tau_n}+K_{\tau_n}-K_S\,|\,\Fcal^\Lambda_S]$ and $U_{\tau_n}-\eta_{\tau_n}=Y_{\tau_n}-\xi_{\tau_n}$,
		\[
		\mathbb E[\mathrm{gap}_n]=\mathbb E[U_S-\eta_{\tau_n}]\to0 .
		\]
		Moreover $0\le\mathrm{gap}_n\le H:=\sup|Y|+\xi^*+A_T+C_T\in L^2$. So $\mathrm{gap}_n\to0$ in probability, and, $(\mathrm{gap}_n^2)$ being dominated by $H^2$, $\mathbb E[\mathrm{gap}_n^2]\to0$.
		
		\emph{Conclusion.} By \eqref{eq:gap} and the moment bound of Lemma~\ref{lem:gap},
		\[
		\mathbb E\bigl[Y_S-\Ecal^{f,\Lambda}_{S,\tau_n}[\xi_{\tau_n}]\bigr]\le\mathbb E\Bigl[\sup_r\Gamma^{S,n}_r\cdot\mathrm{gap}_n\Bigr]\le2e^{\beta T/2}\,\|\mathrm{gap}_n\|_{L^2}\to0 .
		\]
		This proves (d). Since $Y_S-\esssup_\tau\Ecal^{f,\Lambda}_{S,\tau}[\xi_\tau]\ge0$ has expectation at most $\mathbb E[Y_S-\Ecal^{f,\Lambda}_{S,\tau_n}[\xi_{\tau_n}]]$ for every $n$, it vanishes a.s., which proves (a).
		
		\emph{(b) $Y$ is an $\Ecal^{f,\Lambda}$-supermartingale dominating $\xi$.} For $S\le S'$ in $\T^\Lambda$, \eqref{eq:gap} with $\tau=S'$ and $X=Y_{S'}$ gives $Y_S-\Ecal^{f,\Lambda}_{S,S'}[Y_{S'}]=\mathbb E[\int_{[S,S']}\Gamma^S\dd K\,|\,\Fcal^\Lambda_S]\ge0$, and $Y\ge\xi$ by (SK1).
		
		\emph{(b) Minimality.} Let $V\in\mathcal D^{2,\Lambda}$ be an $\Ecal^{f,\Lambda}$-supermartingale with $V\ge\xi$. By monotonicity (Theorem~\ref{thm:Lambda-expectation}(i)),
		\[
		V_S\ge\Ecal^{f,\Lambda}_{S,\tau}[V_\tau]\ge\Ecal^{f,\Lambda}_{S,\tau}[\xi_\tau]\quad\text{for all }\tau\in\T^\Lambda_S,
		\]
		so $V_S\ge Y_S$ by (a).
		
		\emph{(c)} By \eqref{eq:gap} with $X=\xi_{\tau^*}$, optimality means that the conditional expectation of the nonnegative quantity $\Gamma^S_{\tau^*}(Y_{\tau^*}-\xi_{\tau^*})+\int_{[S,\tau^*]}\Gamma^S\dd K$ vanishes. Since $\Gamma^S>0$, this is equivalent to $Y_{\tau^*}=\xi_{\tau^*}$ and $K_{\tau^*}=K_S$. The martingale statement follows from \eqref{eq:gap} with $X=Y_{S'}$, $S\le S'\le\tau^*$, since $K$ is constant on $\llbracket S,\tau^*\rrbracket$.
	\end{proof}
	
	\begin{remark}[Comments]\label{rem:Lipschitz-gain}
		\begin{enumerate}[label=(\alph*),leftmargin=*]
			\item \emph{No circular hypothesis.} Theorem~\ref{thm:nonlinear-stopping} is proved without any aggregation, recollement or regularity hypothesis on the nonlinear value family. Its aggregation is a \emph{consequence} of the well-posedness of the $\Lambda$-RBSDE.
			\item \emph{No divided stopping times needed for the value.} Statement (d) produces $\varepsilon$-optimal stopping rules \emph{within} $\T^\Lambda$. The argument transfers the upward-directedness of the linear problem through the gap formula; no entrance time $T^\lambda_S$, which need not be a $\Lambda$-stopping time \cite[Rem.~2.34]{BankBesslich2019}, is used. Divided stopping times are needed only to \emph{attain} the value; see Section~\ref{sec:divided}.
			\item \emph{Where the Meyer structure enters.} The Meyer structure enters the gap formula only through Lemma~\ref{lem:null-perturbation}. The payoff seen by the optional lift is $\xi_\tau+(N_\tau-{}^{\Lambda}N_\tau)$, and the $\Lambda$-nonlinear expectation does not distinguish it from $\xi_\tau$.
		\end{enumerate}
	\end{remark}
	
	\section{Divided stopping times and the irregular case}\label{sec:divided}
	
	Theorem~\ref{thm:nonlinear-stopping} identifies $Y_S$ with the value of the nonlinear problem over $\T^\Lambda_S$, but this value need not be attained. Two features of a general obstacle can prevent attainment:
	\begin{itemize}[leftmargin=*]
		\item the obstacle may only be approached from the left, at a predictable time, or from the right;
		\item the natural candidate time $T$ may fail to be a $\Lambda$-stopping time \cite[Rem.~2.34, 2.43]{BankBesslich2019}.
	\end{itemize}
	El Karoui's \emph{divided stopping times} \cite{ElKaroui1981} resolve this in the linear case by splitting $\Omega$ into three pieces on which one stops \emph{just before}, \emph{at}, or \emph{just after} $T$. We show that the same relaxation attains the value of the \emph{nonlinear} problem, with payoffs evaluated by $\Ecal^{f,\Lambda}$. The proof extends the gap formula of Lemma~\ref{lem:gap} to divided stopping times. One genuinely Meyer-specific term has to be removed: the discrepancy $N_T-{}^{\Lambda}N_T$ on the piece where one stops exactly at $T$. It is removed by a null-perturbation argument (Lemma~\ref{lem:null-perturbation-div}).
	
	Throughout, (A$_\Lambda$) and (A$_f$) hold, $\xi$ is an obstacle, and $(Y,Z,N,A,C)$ is the solution of the $\Lambda$-RBSDE with data $(f,\xi)$. We write $K:=A+C_-$, and $T_{\rm h}$ for the time horizon, previously denoted $T$, whenever confusion is possible.
	
	\subsection{Definitions}
	
	\begin{definition}[El Karoui {\cite[Def.~2.37]{ElKaroui1981}}, {\cite[Def.~2.36]{BankBesslich2019}}]\label{def:divided}
		A \emph{divided stopping time} is a quadruple $\sigma=(T,W^-,W,W^+)$ with the following properties:
		\begin{itemize}[leftmargin=*]
			\item $T$ is an $\mathbb F$-stopping time with values in $[0,T_{\rm h}]$;
			\item $(W^-,W,W^+)$ is a partition of $\Omega$;
			\item $W^-\in\Fcal_{T-}$, $W^-\cap\{T=0\}=\emptyset$, and $T_{W^-}$ is predictable;
			\item $W\in\Fcal_T$ and $T_W\in\T^\Lambda\cup\{\infty\}$;
			\item $W^+\in\Fcal_T$ and $W^+\cap\{T=T_{\rm h}\}=\emptyset$.
		\end{itemize}
		For $S\in\T^\Lambda$ we write $\sigma\ge S$ if $T\ge S$, and $T>S$ on $W^-$.
		
		For a làdlàg process $X$, the value of $X$ at $\sigma$ is
		\[
		X_\sigma:=X_{T-}\1_{W^-}+X_T\1_W+X_{T+}\1_{W^+}.
		\]
		The payoff of the obstacle at $\sigma$ is
		\[
		\xi_\sigma:=\xi^{\leftarrow}_T\1_{W^-}+\xi_T\1_W+\xi^{\rightarrow}_T\1_{W^+}\in L^2(\Fcal_T),
		\]
		which is measurable by the properties of $\xi^{\leftarrow}$ and $\xi^{\rightarrow}$ in Section~\ref{sec:linear-Snell}.
	\end{definition}
	
	Every $\tau\in\T^\Lambda_S$ defines the divided stopping time $(\tau,\emptyset,\Omega,\emptyset)\ge S$, with payoff $\xi_\tau$. The \emph{nonlinear value of $\sigma$ at $S$} is $\Ecal^{f,\Lambda}_{S,T}[\xi_\sigma]$. It is well defined by Definition~\ref{def:Lambda-expectation}, because only $S$ is required to be a $\Lambda$-stopping time there.
	
	For $\sigma\ge S$ and a process $H$, put
	\begin{equation}\label{eq:increment-divided}
		\int_{[S,\sigma]}H\dd K:=\int_{]S,T[}H_r\dd A_r+H_T\Delta A_T\1_{(W\cup W^+)\cap\{T>S\}}+\sum_{S\le r<T}H_r\Delta C_r+H_T\Delta C_T\1_{W^+}.
	\end{equation}
	Formula \eqref{eq:increment-divided} is the increase of $K$ between $S$ and $\sigma$. On $W^-$ one stops before the predictable jump $\Delta A_T$. On $W$ one stops after $\Delta A_T$ and before the right jump $\Delta C_T$. On $W^+$ one stops after both. The jump $\Delta A_S$ is not counted when $T=S$, since it is already contained in $K_S=A_S+C_{S-}$. With this convention,
	\[
	\int_{[S,\sigma]}\dd K=
	\begin{cases}
		(A_{T-}-A_S)+(C_{T-}-C_{S-}) & \text{on } W^-,\\
		(A_T-A_S)+(C_{T-}-C_{S-}) & \text{on } W,\\
		(A_T-A_S)+(C_T-C_{S-}) & \text{on } W^+.
	\end{cases}
	\]
	
	\subsection{Gap formula at divided stopping times}
	
	\begin{lemma}[Null perturbation at a Meyer piece]\label{lem:null-perturbation-div}
		Let $S\in\T^\Lambda$, let $T\ge S$ be an $\mathbb F$-stopping time, and let $\tau\in\T^\Lambda$ with $\tau\ge S$. Let $D\in L^2(\Fcal_\tau)$ with $\mathbb E[D\,|\,\Fcal^\Lambda_\tau]=0$ and $D=0$ on $\{\tau\neq T\}$. Then, for every $X\in L^2(\Fcal_T)$,
		\[
		\Ecal^{f,\Lambda}_{S,T}[X+D]=\Ecal^{f,\Lambda}_{S,T}[X].
		\]
	\end{lemma}
	
	\begin{proof}
		\emph{A one-jump martingale.} As in Step~2 of the proof of Theorem~\ref{thm:Lambda-expectation}(iv), the process $m:=D\1_{\llbracket\tau,T_{\rm h}\rrbracket}$ belongs to $\Mcal^2_\perp$; this uses $\Fcal_{\tau-}\subseteq\Fcal^\Lambda_\tau$. Since $D=0$ off $\{\tau=T\}$, on $\llbracket0,T\rrbracket$ the process $m$ vanishes except on the graph $\llbracket T_{\{\tau=T\}}\rrbracket$, and $m_T=D$.
		
		\emph{Perturbed solution.} Let $(y,z,n)$ solve \eqref{eq:BSDE-general} with data $(f^T,X)$. Then $y+m$ coincides with $y$ on $\llbracket0,T\llbracket$, and $y_T+m_T=X+D$. For $t\le T$,
		\[
		y_t+m_t=X+D+\int_t^Tf(r,y_r+m_r,z_r)\dd r-\int_t^Tz_r\dd W_r-\bigl((n+m)_T-(n+m)_t\bigr),
		\]
		because $m_r=0$ for $r<T$, so the driver is unchanged $\dd r$-a.e. By uniqueness, $\Ecal^f_{\cdot,T}[X+D]=y+m$ on $\llbracket0,T\rrbracket$.
		
		\emph{Projection.} Therefore
		\[
		\Ecal^f_{S,T}[X+D]-\Ecal^f_{S,T}[X]=m_S=D\1_{\{\tau=S\}},
		\]
		using $S\le\tau$ and $S\le T$. By Lemma~\ref{lem:FLambdaS}(b), $\{\tau=S\}\in\Fcal^\Lambda_S\subseteq\Fcal^\Lambda_\tau$, so $\mathbb E[D\1_{\{\tau=S\}}\,|\,\Fcal^\Lambda_S]=0$.
	\end{proof}
	
	\begin{lemma}[Gap formula at divided stopping times]\label{lem:gap-div}
		Let $S\in\T^\Lambda$, let $\sigma=(T,W^-,W,W^+)\ge S$ be a divided stopping time, and let $X\in L^2(\Fcal_T)$. There is a continuous process $\Gamma^S>0$ with $\Gamma^S_S=1$ and $\mathbb E[\sup_{[S,T]}(\Gamma^S)^2\,|\,\Fcal_S]\le4e^{\beta T_{\rm h}}$ such that
		\begin{equation}\label{eq:gap-div}
			Y_S-\Ecal^{f,\Lambda}_{S,T}[X]=\mathbb E\Bigl[\Gamma^S_T\,(Y_\sigma-X)+\int_{[S,\sigma]}\Gamma^S\dd K\ \Big|\ \Fcal^\Lambda_S\Bigr].
		\end{equation}
	\end{lemma}
	
	\begin{proof}
		\emph{Step 1: removing the Meyer discrepancy on $W$.} Let $\tau:=T_W\wedge T_{\rm h}\in\T^\Lambda$. Then $\tau\ge S$, and $\tau=T$ on $W$. Put $D:=N_\tau-{}^{\Lambda}N_\tau$. On $W^c$ we have $\tau=T_{\rm h}$, so $D=0$ there, because $N_{T_{\rm h}}={}^{\Lambda}N_{T_{\rm h}}$ (see the remarks after Definition~\ref{def:LambdaRBSDE}). Hence $D=0$ on $\{\tau\ne T\}$ and
		\[
		D=(N_T-{}^{\Lambda}N_T)\1_W=:D_W .
		\]
		By Lemma~\ref{lem:null-perturbation-div},
		\[
		\Ecal^{f,\Lambda}_{S,T}[X+D_W]=\Ecal^{f,\Lambda}_{S,T}[X].
		\]
		
		\emph{Step 2: linearization.} Let $\widetilde Y$ be the optional lift. Exactly as in the proof of Lemma~\ref{lem:gap}, with the $\mathbb F$-stopping time $T$ in place of $\tau$ and the terminal value $X':=X+D_W$,
		\[
		\widetilde Y_S-\Ecal^f_{S,T}[X']=\mathbb E\Bigl[\Gamma^S_T(\widetilde Y_T-X')+\int_{]S,T]}\Gamma^S\dd A+\sum_{S\le r<T}\Gamma^S_r\Delta C_r\ \Big|\ \Fcal_S\Bigr].
		\]
		
		\emph{Step 3: rearrangement.} By Lemma~\ref{lem:lift}(b)--(c),
		\[
		\widetilde Y_{T-}=Y_{T-},\qquad \widetilde Y_{T+}=Y_{T+},\qquad \widetilde Y_T=Y_T+D_W\ \text{on } W .
		\]
		Hence
		\[
		\widetilde Y_T-X'=(Y_\sigma-X)+(\Delta N_T-\Delta A_T)\1_{W^-}+\Delta C_T\1_{W^+}.
		\]
		Substituting, the integrand inside the conditional expectation becomes
		\[
		\Gamma^S_T(Y_\sigma-X)+\int_{[S,\sigma]}\Gamma^S\dd K+\Gamma^S_T\Delta N_T\1_{W^-}.
		\]
		
		\emph{Step 4: the predictable jump.} The last term has zero $\Fcal_S$-conditional expectation. Indeed, $T_{W^-}$ is predictable, $\Gamma^S_T\1_{W^-}$ is $\Fcal_{T-}$-measurable, and $G\cap W^-=G\cap\{S<T\}\cap W^-\in\Fcal_{T-}$ for $G\in\Fcal_S$. Moreover $\mathbb E[\Delta N_{T_{W^-}}\,|\,\Fcal_{T_{W^-}-}]=0$.
		
		\emph{Step 5: projection.} Take $\mathbb E[\,\cdot\,|\,\Fcal^\Lambda_S]$, and use $\mathbb E[\widetilde Y_S\,|\,\Fcal^\Lambda_S]=Y_S$ together with Step~1.
	\end{proof}
	
	\subsection{Attainment of the nonlinear value}
	
	\begin{theorem}[Nonlinear divided optimal stopping]\label{thm:divided}
		Let $S\in\T^\Lambda$.
		\begin{enumerate}[label=\textup{(\alph*)}]
			\item For every divided stopping time $\sigma=(T,W^-,W,W^+)\ge S$,
			\[
			Y_S\ge\Ecal^{f,\Lambda}_{S,T}[\xi_\sigma].
			\]
			\item Let $T^S:=\inf\{u\ge S:\ A_u+C_u>A_S+C_{S-}\}\wedge T_{\rm h}$, and define
			\[
			K^-_S:=\{A_{T^S}>A_S\},\qquad
			K_S:=\{A_{T^S}=A_S,\ C_{T^S}>C_{S-}\}\cup\{A_{T^S}+C_{T^S}=A_S+C_{S-},\ T^S=T_{\rm h}\},
			\]
			\[
			K^+_S:=\{A_{T^S}+C_{T^S}=A_S+C_{S-},\ T^S<T_{\rm h}\}.
			\]
			Then $\sigma_S:=(T^S,K^-_S,K_S,K^+_S)$ is a divided stopping time with $\sigma_S\ge S$, and
			\[
			Y_S=\Ecal^{f,\Lambda}_{S,T^S}[\xi_{\sigma_S}].
			\]
			Consequently
			\[
			Y_S=\max_{\sigma\ge S\ \text{divided}}\Ecal^{f,\Lambda}_{S,T}[\xi_\sigma]=\esssup_{\tau\in\T^\Lambda_S}\Ecal^{f,\Lambda}_{S,\tau}[\xi_\tau].
			\]
			\item A divided stopping time $\sigma\ge S$ is optimal if and only if both of the following hold:
			\begin{itemize}[leftmargin=*]
				\item $Y_\sigma=\xi_\sigma$ a.s.;
				\item $\int_{[S,\sigma]}\dd K=0$ a.s.
			\end{itemize}
		\end{enumerate}
	\end{theorem}
	
	\begin{proof}
		\emph{(a)} Since $Y\ge\xi$ up to evanescence, we have $Y_-\ge\xi^{\leftarrow}$ and $Y_+\ge\xi^{\rightarrow}$, hence $Y_\sigma\ge\xi_\sigma$. Apply \eqref{eq:gap-div} with $X=\xi_\sigma$; the right-hand side is nonnegative.
		
		\emph{(b) Reduction to the linear problem.} As in the proof of Theorem~\ref{thm:nonlinear-stopping}, $U:=Y+\int_0^\cdot f(r,Y_r,Z_r)\dd r$ is the $\Lambda$-Snell envelope of $\eta:=\xi+\int_0^\cdot f(r,Y_r,Z_r)\dd r$, and it has the same reflection processes $A$ and $C$.
		
		\emph{(b) $\sigma_S$ is a divided stopping time.} Apply \cite[Th.~2.40]{BankBesslich2019} (El Karoui \cite[Th.~2.40]{ElKaroui1981}) to the nonnegative shifted obstacle $\hat\eta=\eta+L^\eta$ on the extended horizon of Remark~\ref{rem:horizon}. Shifting by a $\Lambda$-martingale does not change $(A,C)$. This shows that $(T^S,K^-_S,K_S,K^+_S)$ is a divided stopping time, with the following convention: on $\{K$ does not increase on $[S,T_{\rm h}]\}$, where the infimum in El Karoui's definition is $+\infty$, we stop at the deterministic, hence $\Lambda$-, time $T_{\rm h}$ and put the event into $K_S$. It also shows that $\hat U_{\sigma_S}=\hat\eta_{\sigma_S}$. Since $\int_0^\cdot f\dd r$ is continuous and $L^\eta$ has left and right limits with $\overline{\eta+L^\eta}^{\leftarrow}=\eta^{\leftarrow}+L^\eta_-$ and similarly on the right, this is equivalent to $U_{\sigma_S}=\eta_{\sigma_S}$, hence to $Y_{\sigma_S}=\xi_{\sigma_S}$. On $\{T^S=T_{\rm h}\}\cap K_S$ this holds because $Y_{T_{\rm h}}=\xi_{T_{\rm h}}$.
		
		\emph{(b) No increase of $K$ before $\sigma_S$.} By definition of $T^S$, for $u\in[S,T^S)$ we have $A_u+C_u\le A_S+C_{S-}$. Since $A_u\ge A_S$ and $C_u\ge C_{S-}$, this forces $A_u=A_S$ and $C_u=C_{S-}$ on $[S,T^S)$. Hence, on $\{T^S>S\}$, $A_{T^S-}=A_S$ and $C_{T^S-}=C_{S-}$; on $\{T^S=S\}$, $C_{T^S-}=C_{S-}$ trivially, while the jump $\Delta A_S$ is not counted in $\int_{[S,\sigma_S]}\dd K$. Moreover $K^-_S\subseteq\{T^S>S\}$, because $A_S>A_S$ is impossible. It follows that:
		\begin{itemize}[leftmargin=*]
			\item on $K^-_S$, $\int_{[S,\sigma_S]}\dd K=(A_{T^S-}-A_S)+(C_{T^S-}-C_{S-})=0$;
			\item on $K_S$, $\int_{[S,\sigma_S]}\dd K=(A_{T^S}-A_S)+(C_{T^S-}-C_{S-})=0$, using $A_{T^S}=A_S$ in the definition of $K_S$;
			\item on $K^+_S$, $\int_{[S,\sigma_S]}\dd K=(A_{T^S}-A_S)+(C_{T^S}-C_{S-})=0$, by the definition of $K^+_S$.
		\end{itemize}
		
		\emph{(b) Conclusion.} By \eqref{eq:gap-div} with $X=\xi_{\sigma_S}$, both terms on the right-hand side vanish, so $Y_S=\Ecal^{f,\Lambda}_{S,T^S}[\xi_{\sigma_S}]$. The last identity in (b) combines this with (a) and Theorem~\ref{thm:nonlinear-stopping}(a).
		
		\emph{(c)} By \eqref{eq:gap-div}, $\sigma$ is optimal if and only if the conditional expectation of the nonnegative quantity $\Gamma^S_T(Y_\sigma-\xi_\sigma)+\int_{[S,\sigma]}\Gamma^S\dd K$ vanishes. Since $\Gamma^S>0$, this is equivalent to the two conditions.
	\end{proof}
	
	\begin{remark}
		\begin{enumerate}[label=(\alph*),leftmargin=*]
			\item \emph{The two divided times.} The divided stopping time $\sigma_S$ is El Karoui's \emph{largest} optimal divided time, built from the reflection $(A,C)$. The one built from the entrance times $T^\lambda_S$ \cite[Prop.~2.35, Th.~2.39]{BankBesslich2019} is the \emph{smallest}. By Theorem~\ref{thm:divided}(c) and \cite[Rem.~2.41]{BankBesslich2019}, every optimal ordinary stopping time lies between the two.
			\item \emph{The same divided time for every driver.} The relaxation is \emph{the same} for every Lipschitz driver. The divided stopping times are read off from the reflection processes of the RBSDE alone, and the driver enters only through the weights $\Gamma^S$, which are positive and hence irrelevant for optimality.
		\end{enumerate}
	\end{remark}
	
	\subsection{When the value is attained by a $\Lambda$-stopping time}
	
	\begin{corollary}\label{cor:ordinary-optimal}
		Let $S\in\T^\Lambda$ and let $\sigma_S=(T^S,K^-_S,K_S,K^+_S)$ be as in Theorem~\ref{thm:divided}. Assume:
		\begin{enumerate}[label=\textup{(\roman*)}]
			\item $T^S\in\T^\Lambda$;
			\item $\xi^{\leftarrow}_{T^S}\le\xi_{T^S}$ on $K^-_S$ and $\xi^{\rightarrow}_{T^S}\le\xi_{T^S}$ on $K^+_S$.
		\end{enumerate}
		Then $T^S$ is an optimal stopping time in $\T^\Lambda_S$, and $Y_S=\Ecal^{f,\Lambda}_{S,T^S}[\xi_{T^S}]$.
		
		Condition (i) holds when $\Lambda=\Ocal(\mathbb F)$. Condition (ii) holds when the paths of $\xi$ are upper semicontinuous.
	\end{corollary}
	
	\begin{proof}
		By (ii), $\xi_{T^S}\ge\xi_{\sigma_S}$. By monotonicity of $\Ecal^{f,\Lambda}$ and Theorem~\ref{thm:divided}(b),
		\[
		\Ecal^{f,\Lambda}_{S,T^S}[\xi_{T^S}]\ge\Ecal^{f,\Lambda}_{S,T^S}[\xi_{\sigma_S}]=Y_S .
		\]
		By (i) and Theorem~\ref{thm:nonlinear-stopping}(a), the reverse inequality holds.
	\end{proof}
	
	\begin{remark}[Where general Meyer fields differ]\label{rem:Meyer-obstruction}
		For $\Lambda=\Ocal(\mathbb F)$, Corollary~\ref{cor:ordinary-optimal} recovers the existence of optimal stopping times for upper semicontinuous obstacles in the nonlinear optional setting \cite{Grigorova2020}. For a general Meyer field, condition (i) is a genuine restriction: $T^S$ is only an $\mathbb F$-stopping time, and even for continuous obstacles an optimal $\Lambda$-stopping time may fail to exist. A typical instance is $\Lambda=\Pcal(\mathbb F)$, where the optimal stopping rule is a totally inaccessible time. Divided stopping times are then the correct objects, and Theorem~\ref{thm:divided} shows that they suffice in the nonlinear case without any additional assumption.
	\end{remark}
	
	\begin{example}[Complete irregularity]\label{ex:irregular}
		Let $T_{\rm h}=2$, let $f(t,y,z)=-\rho y$ with $\rho\ge0$ (discounting), and let $\xi$ be deterministic, hence $\Lambda$-measurable for every Meyer field. In both cases below the nonlinear expectation reduces to discounting, $\Ecal^{f,\Lambda}_{0,\tau}[x]=e^{-\rho\tau}x$ for deterministic $x$ and $\tau$.
		\begin{enumerate}[label=(\alph*),leftmargin=*]
			\item \emph{Approach from the left.} Take $\xi_t=t$ for $t<1$ and $\xi_t=0$ for $t\in[1,2]$. For $\rho\le1$ the map $t\mapsto te^{-\rho t}$ is increasing on $[0,1)$, so
			\[
			Y_0=\sup_{t<1}te^{-\rho t}=e^{-\rho},
			\]
			and this supremum is not attained. It is attained by the divided time $(1,\Omega,\emptyset,\emptyset)$, with payoff $\xi^{\leftarrow}_1=1$.
			\item \emph{Approach from the right.} Take $\xi_t=0$ for $t\le1$ and $\xi_t=2-t$ for $t\in(1,2]$. The map $t\mapsto(2-t)e^{-\rho t}$ is decreasing on $(1,2]$, so $Y_0=e^{-\rho}$ is approached as $t\downarrow1$ but not attained. It is attained by the divided time $(1,\emptyset,\emptyset,\Omega)$, with payoff $\xi^{\rightarrow}_1=1$.
		\end{enumerate}
		In case (a) the reflection is a single predictable jump: $\Delta A_1>0$ and $C=0$ on $[0,1]$. In case (b) it is a single right jump $\Delta C_1>0$. In both cases this is in accordance with Theorem~\ref{thm:Lambda-Snell}(c).
	\end{example}
	
	\section*{Some extra remarks}\label{sec:conclusion}
	
	The value representation of Theorem~\ref{thm:nonlinear-stopping} already gives two structural properties. We record them with their short proofs.
	
	\begin{proposition}[Comparison for ordered data]\label{prop:comparison-simple}
		Let $(f^i,\xi^i)$, $i=1,2$, satisfy (A$_f$) and be obstacles. Assume that $\xi^1\le\xi^2$ up to evanescence and that $f^1(t,y,z)\le f^2(t,y,z)$ for all $(y,z)$, $\dd\mathbb P\otimes\dd t$-a.e. Then the solutions of the corresponding $\Lambda$-RBSDEs satisfy $Y^1\le Y^2$ up to evanescence.
	\end{proposition}
	
	\begin{proof}
		Let $S\in\T^\Lambda$ and $\tau\in\T^\Lambda_S$. By Theorem~\ref{thm:Lambda-expectation}(i),
		\[
		\Ecal^{f^1,\Lambda}_{S,\tau}[\xi^1_\tau]\le\Ecal^{f^2,\Lambda}_{S,\tau}[\xi^2_\tau].
		\]
		Taking the essential supremum over $\tau$ and using \eqref{eq:nonlinear-value} gives $Y^1_S\le Y^2_S$. Lemma~\ref{lem:esssup-sup} concludes.
	\end{proof}
	
	\begin{proposition}[Value of information]\label{prop:value-information}
		Let $\Lambda_1\subseteq\Lambda_2$ both satisfy (A$_\Lambda$), and let $\xi$ be a $\Lambda_1$-measurable obstacle. Denote by $Y^{\Lambda_i}$ the first component of the solution of the $\Lambda_i$-RBSDE with data $(f,\xi)$. Then
		\[
		Y^{\Lambda_1}\le{}^{\Lambda_1}\bigl(Y^{\Lambda_2}\bigr)\quad\text{up to evanescence}.
		\]
		In particular $Y^{\Lambda_1}_0\le Y^{\Lambda_2}_0$, and
		\[
		Y^{\Pcal(\mathbb F)}\le{}^{\Pcal}\bigl(Y^{\Lambda}\bigr),\qquad
		Y^{\Lambda}\le{}^{\Lambda}\bigl(Y^{\Ocal(\mathbb F)}\bigr)
		\]
		for every $\Lambda$ satisfying (A$_\Lambda$) and every $\Pcal(\mathbb F)$-measurable obstacle $\xi$.
	\end{proposition}
	
	\begin{proof}
		Let $S\in\T^{\Lambda_1}$ and $\tau\in\T^{\Lambda_1}_S$. Then $S,\tau\in\T^{\Lambda_2}$, and $\xi$ is also $\Lambda_2$-measurable. By Theorem~\ref{thm:Lambda-expectation}(v) and Theorem~\ref{thm:nonlinear-stopping}(a) for $\Lambda_2$,
		\[
		\Ecal^{f,\Lambda_1}_{S,\tau}[\xi_\tau]=\mathbb E\bigl[\Ecal^{f,\Lambda_2}_{S,\tau}[\xi_\tau]\,\big|\,\Fcal^{\Lambda_1}_S\bigr]\le\mathbb E\bigl[Y^{\Lambda_2}_S\,\big|\,\Fcal^{\Lambda_1}_S\bigr]={}^{\Lambda_1}\bigl(Y^{\Lambda_2}\bigr)_S .
		\]
		Taking the essential supremum over $\tau\in\T^{\Lambda_1}_S$ and using Theorem~\ref{thm:nonlinear-stopping}(a) for $\Lambda_1$ gives $Y^{\Lambda_1}_S\le{}^{\Lambda_1}(Y^{\Lambda_2})_S$. Lemma~\ref{lem:esssup-sup} concludes. The remaining statements are special cases; for the first one note that $\Fcal^{\Lambda_1}_0=\Fcal_0=\Fcal^{\Lambda_2}_0$.
	\end{proof}
	
	\begin{remark}[Further directions]\label{rem:perspectives}
		\begin{enumerate}[label=(\alph*),leftmargin=*]
			\item \emph{Finer comparison.} Proposition~\ref{prop:comparison-simple} requires the drivers to be ordered everywhere. A comparison theorem in which $f^1\le f^2$ is only required along one of the two solutions, as well as a strict comparison principle, calls for a Tanaka-type version of Theorem~\ref{thm:Ito-Mertens} for $(\delta Y^+)^2$. In such a version the coupling term $\sum(\delta N-{}^{\Lambda}\delta N)\Delta\delta C$ has to be controlled on the set $\{\delta Y>0\}$.
			\item \emph{The gain of information.} Proposition~\ref{prop:value-information} shows that more Meyer information can only increase the value. Quantifying the gap ${}^{\Lambda_1}(Y^{\Lambda_2})-Y^{\Lambda_1}$, for instance for the fields $\Lambda_\tau$ of Example~\ref{ex:Meyer-fields} in a progressively enlarged filtration \cite{MansuyYor2006}, is a natural question.
			\item \emph{Extensions.} Natural extensions are doubly reflected equations, drivers depending on the jump component through a random measure, and penalization schemes adapted to $\Lambda$.
		\end{enumerate}
	\end{remark}

	\section*{Funding}
	No funding was received for this work.
	
	\section*{Competing interests}
	The authors declare that they have no competing interests.
	
	\section*{Statement on AI use}
	Artificial intelligence (AI) tools were used to assist with
	linguistic editing, improve the clarity and readability of
	the manuscript, and support the verification of certain
	auxiliary mathematical results. All mathematical arguments,
	proofs, and results were independently checked and validated
	by the authors, who take full responsibility for the accuracy,
	correctness, originality, and integrity of the entire
	manuscript.
	

\end{document}